\documentclass[reqno]{amsart}

\usepackage{amssymb}
\usepackage{mathrsfs}
\usepackage[initials,nobysame]{amsrefs}
\usepackage[hidelinks,bookmarks=false]{hyperref}
\usepackage{orcidlink}

\theoremstyle{plain}
\newtheorem{maintheorem}{Theorem}

\newtheorem{theorem}{Theorem}[section]
\newtheorem{lemma}[theorem]{Lemma}
\newtheorem{proposition}[theorem]{Proposition}
\newtheorem{corollary}[theorem]{Corollary}

\theoremstyle{definition}

\theoremstyle{remark}

\numberwithin{equation}{section}

\title{On subgroups of the same exponent in finite groups}
\author[Songtai Li]{Songtai Li\texorpdfstring{\,\orcidlink{0009-0002-8976-552X}}{}}
\address{School of Mathematics and Statistics, Southwest University,
  Chongqing 400715, People's Republic of China}
\email{lstflian@163.com}
\author[Heng Lv]{Heng Lv\texorpdfstring{\,\orcidlink{0000-0003-2103-4915}}{}}
\address{School of Mathematics and Statistics, Southwest University,
  Chongqing 400715, People's Republic of China}
\email{lvh529@163.com}
\date{}
\dedicatory{}

\begin{document}

\begin{abstract}
    In Problem~20.49 of the \emph{Kourovka Notebook}, A.~Lucchini asked whether every finite group contains a $2$-generated subgroup of the same exponent.
    We answer this question in the negative by constructing, for every $2$-power $q\geq 4$, a finite group of exponent $30q$ with no such subgroup.
    We show that $120$ is the least possible exponent of a counterexample and determine when this minimum is attained.
    On the positive side, a finite group has a $2$-generated subgroup of the same exponent if each Sylow $p$-subgroup has nilpotency class at most $p$.
    We also give a sufficient condition for the existence of such a subgroup in terms of the solvable residual and its radical.
    In particular, the same conclusion holds for every finite group that is an extension of a direct product of non-abelian simple groups by a solvable group.
\end{abstract}

\maketitle

\section{Introduction}
\label{sec:introduction}

For a finite group $G$, denote by $d(G)$ the minimum number of generators of $G$ and by $\exp G$ the least common multiple of its element orders.
In~\cite{lucchiniBoundedlyGeneratedSubgroups2012}*{Theorem~D}, it was shown that every finite group $G$ has a subgroup $H$ such that $\exp H=\exp G$ and $d(H)\leq 4$.
This bound was subsequently reduced to $3$ in~\cite{detomiProbabilisticGenerationFinite2013a}*{Theorem~1.6}.
For finite solvable groups, an upper bound of $2$ was established in~\cite{lucchiniBoundedlyGeneratedSubgroups2012}*{Theorem~E}.
In Problem~20.49 of the \emph{Kourovka Notebook}~\cite{khukhroUnsolvedProblemsGroup2026}, Lucchini asked whether the bound of $2$ also holds for arbitrary finite groups.

We answer this question in the negative.
Let $\mathcal T$ denote the class of finite groups that contain a $2$-generated subgroup of the same exponent.
Our first result gives a family of groups outside $\mathcal T$ with normal Heisenberg $2$-subgroups.
Here we use Heisenberg groups associated with bilinear maps on abelian groups, as defined in Section~\ref{sec:proof-theorem-a}.

\begin{maintheorem}\label{thm:counterexample}
    For every $2$-power $q$ with $q\geq 4$, there exists a finite group $G\notin\mathcal T$ of exponent $30q$ with a normal Heisenberg $2$-subgroup $Q$ of exponent $2q$ such that $G/Q\cong \operatorname{SL}_2(5)$.
\end{maintheorem}

The construction in Theorem~\ref{thm:counterexample} starts from the group $L$ in~\cite{detomiCoprimeInvariableGeneration2015}*{Proposition~3.2}, which has $d(L)=3$ but contains a $2$-generated subgroup of the same exponent.
We construct a finite group $G$ and an epimorphism $\varphi\colon G\to L$ such that $H^\varphi=L$ for every subgroup $H\leq G$ with $\exp H=\exp G$.
Thus $d(H)\geq 3$ for every such $H$, and therefore the general upper bound of $3$ is optimal.
Taking $q=4$ in Theorem~\ref{thm:counterexample} gives a counterexample of exponent $120$.
The next result shows that $120$ is the least possible exponent of a counterexample and characterises when this minimum is attained.

\begin{maintheorem}\label{thm:minimum-exponent}
    Let $G$ be a finite group with $G\notin \mathcal T$.
    Then there exists a prime $p$ such that
    \begin{equation*}
        p^2(p,6)\mid \exp G.
    \end{equation*}
    In particular, $\exp G\geq 120$, with equality if and only if the following hold:
    \begin{enumerate}
        \item $G/O_2(G)\cong A_5$.
        \item $O_2(G)$ contains no subgroup isomorphic to $C_{16}\times C_2$.
    \end{enumerate}
\end{maintheorem}

In the proofs of Theorems~\ref{thm:minimum-exponent} and~\ref{thm:sylow-class}, we start with a finite group $G\notin\mathcal T$ and choose a subgroup $M\leq G$ of least order with $\exp M=\exp G$.
Then $M\notin\mathcal T$ and $M$ is a \emph{minimal exponent group}, meaning that no proper subgroup of $M$ has the same exponent (see~\cite{detomiCoprimeInvariableGeneration2015}*{Section~1}).
The general upper bound gives $d(M)=3$.
Proposition~\ref{prop:critical-sylow} shows, for some prime $p$, a $p$-subgroup with exponent $\exp_p M$ that is generated by elements of smaller order.
It also places this subgroup inside a larger $p$-subgroup whose elements outside it all have smaller order.
For the prime $p$ given by Proposition~\ref{prop:critical-sylow}, the proof of Theorem~\ref{thm:minimum-exponent} excludes the cases $\exp_p M=4$ and $\exp_p M=9$.
The next theorem uses a bound on the nilpotency classes of the Sylow subgroups to exclude the entire configuration in Proposition~\ref{prop:critical-sylow}.

\begin{maintheorem}\label{thm:sylow-class}
    Let $G$ be a finite group.
    If every Sylow $p$-subgroup of~$G$ has class at most~$p$ for all $p\in \pi (G)$, then $G\in\mathcal T$.
\end{maintheorem}

For a finite group $X$, write $R(X)$ for its largest solvable normal subgroup.
Using the solvable residual and its radical, we obtain another sufficient condition for a finite group to lie in $\mathcal T$.

\begin{maintheorem}\label{thm:radical-commutator}
    Let $G$ be a finite non-solvable group and $D$ its solvable residual.
    If $D/R(D)$ is a direct product of non-abelian simple groups and $[R(D),D]$ is abelian, then $G\in\mathcal T$.
\end{maintheorem}

As noted above, $\mathcal T$ contains all finite solvable groups.
It also contains every finite simple group, since every non-abelian finite simple group can be generated by two elements (see~\cite{kantorInvariableGenerationChebotarev2011}*{Theorem~1.3}).
However, Theorem~\ref{thm:counterexample} shows that not every finite non-solvable group belongs to $\mathcal T$.
The following corollary of Theorem~\ref{thm:radical-commutator} gives a class of non-solvable groups in $\mathcal T$.

\begin{corollary}\label{cor:semisimple-normal-subgroup}
    Let $G$ be a finite group with a non-trivial normal subgroup $N$.
    If $N$ is a direct product of non-abelian simple groups and $G/N$ is solvable, then $G\in\mathcal T$.
\end{corollary}

\noindent\textbf{Notation.}
We use standard group-theoretic notation and write
\begin{itemize}
    \item $(a,b)$ for the greatest common divisor of the integers $a$ and $b$;
    \item $o(x)$ for the order of an element $x$;
    \item $\pi(G)$ for the set of prime divisors of $|G|$;
    \item $\exp_p G$ for the $p$-part of $\exp G$, where $p$ is a prime;
    \item $O_p(G)$ for the largest normal $p$-subgroup of $G$;
    \item $G^{(\infty)}$ for the solvable residual of $G$;
    \item $(\gamma_i(G))_{i\geq 1}$ for the lower central series of $G$.
\end{itemize}

All group actions are written on the right.
For a map $\varphi\colon G\to H$, we denote the image of $g\in G$ by $g^\varphi$.
We compose maps from left to right.
For a finite $p$-group $P$ and a nonnegative integer $i$, we set
\begin{equation*}
    \Omega_i(P)=\langle x\in P\mid x^{p^i}=1\rangle,
    \qquad
    \mho_i(P)=\langle x^{p^i}\mid x\in P\rangle.
\end{equation*}

\section{Counterexamples with a normal Heisenberg subgroup}
\label{sec:proof-theorem-a}

Detomi, Lucchini and Roney-Dougal~\cite{detomiCoprimeInvariableGeneration2015}*{Proposition~3.2} constructed a group $L=(A\times A)\rtimes\operatorname{SL}_2(4)$ with $d(L)=3$, where $A$ is the additive group of $\mathbb F_4^2$ and $\operatorname{SL}_2(4)$ acts diagonally on $A\times A$ via its natural action on $A$.
They also showed that its diagonal subgroup, isomorphic to $A\rtimes\operatorname{SL}_2(4)$, has the same exponent as $L$.
This subgroup is $2$-generated by \cite{lucchiniGeneratorsFiniteGroups1997a}*{Theorem~1.1}, so $L\in\mathcal T$.

Our aim is to construct a finite group $G$ and an epimorphism $\varphi\colon G\to L$ such that $S^\varphi=L$ for every subgroup $S\leq G$ with $\exp S=\exp G$.
Detomi and Lucchini use element orders in their example~\cite{detomiInvariableGenerationElements2015}*{Section~5} to show that every subgroup of the same exponent maps onto the prescribed quotient.
In our construction, elements of orders $3$ and $5$ force $S^\varphi$ to map onto $L/V$, where $V=A\times A$, while an element of maximal $2$-power order in $S$ ensures that $S^\varphi$ contains $V$.
The defining bilinear map of a Heisenberg group gives us the required control over element orders.
Specifically, we obtain the normal Heisenberg subgroup of $G$ by taking a central quotient chosen so that elements of maximal $2$-power order in $G$ map to pairs $(v,w)\in V$ with $v$ and $w$ linearly independent over $\mathbb F_4$.

We recall the construction of a Heisenberg group from a bilinear map.
Let $X$, $Y$ and $Z$ be abelian groups, and let $\mu:X\times Y\to Z$ be a bilinear map.
We define $\mathcal H(\mu)$ to be the group on the set $X\times Y\times Z$ with multiplication
\begin{equation*}
    (x,y,z)(x',y',z')=(xx',yy',zz'\mu(x',y)).
\end{equation*}
A group is called a Heisenberg group if it is isomorphic to $\mathcal H(\mu)$ for some such bilinear map $\mu$ (cf.~\cite{szaboFiniteClass22025}*{Definition~4.1 and Remark~4.2}).
We will use two copies of the abelian $2$-group $U$ constructed in Lemma~\ref{lem:a-abelian-cover} as the two factors paired by the bilinear map.

\begin{lemma}\label{lem:a-abelian-cover}
    Let $E$ be a finite group with an involution $z\in Z(E)$, and let $q$ be a $2$-power with $q\geq 2$.
    Assume that $E$ acts on a finite elementary abelian $2$-group $A$ such that $z$ acts trivially.
    Then there exists a finite abelian $2$-group $U$ on which $E$ acts, admitting an $E$-epimorphism $U\to A$.
    Moreover, the following hold:
    \begin{enumerate}
        \item For every $u\in U$, we have $u^z=u^{-1}$.
        \item The group $U$ admits a direct product decomposition $U=D_1\times\cdots\times D_n$, where $n=d(A)|E:\langle z\rangle|$ and $D_i \cong C_q$ for $1\leq i \leq n$.
        \item\label{item:a-abelian-cover-stabilizer} The group $E$ acts on $\{D_1,\ldots ,D_n\}$ and $N_E(D_i)=\langle z\rangle$ for $1\leq i\leq n$.
    \end{enumerate}
\end{lemma}

\begin{proof}
    Set $m=d(A)$.
    Let $D$ be a direct product of $m$ cyclic groups of order $q$.
    Write the base group of the regular wreath product $D\wr E$ as $B=\prod_{x\in E}D_x$, where $D_x=D$ for every $x\in E$.
    Let $\pi_x:B\to D_x$ be the natural projection for each $x\in E$.
    Since $B$ is abelian and $z\in Z(E)$, the commutator mapping $b\mapsto[b,z]$ is an $E$-endomorphism of $B$ with kernel $C_B(z)$ and image $U=[B,z]$.
    Hence every $u\in U$ can be written as $[b,z]$ for some $b\in B$, and then $u^z=[b^z,z]=[b,z]^{-1}=u^{-1}$.

    By the definition of the regular wreath product, we have $(b^y)^{\pi_{xy}}=b^{\pi_x}$ for all $b\in B$ and $x,y\in E$.
    Let $S$ be a transversal of $\langle z\rangle$ in $E$ and set
    \begin{equation*}
        L=\{u\in B\mid u^{\pi_x}=(u^{\pi_{xz}})^{-1}\text{ for all }x\in S\}.
    \end{equation*}
    We show that $U=L$.
    If $u\in U$, then $u^{\pi_x}=(u^z)^{\pi_{xz}}=(u^{\pi_{xz}})^{-1}$ for every $x\in S$, which implies $U\subseteq L$.
    Conversely, if $u\in L$, choose $b\in B$ with $b^{\pi_x}=1$ and $b^{\pi_{xz}}=u^{\pi_x}$ for all $x\in S$.
    For each $x\in S$, the coordinates of $[b,z]$ at $x$ and $xz$ are given by
    \begin{align*}
        [b,z]^{\pi_x}
        &=(b^{\pi_x})^{-1}(b^z)^{\pi_x}
        =b^{\pi_{xz}}
        =u^{\pi_x},\\
        [b,z]^{\pi_{xz}}
        &=(b^{\pi_{xz}})^{-1}(b^z)^{\pi_{xz}}
        =(u^{\pi_x})^{-1}
        =u^{\pi_{xz}}.
    \end{align*}
    Since $E=S\sqcup Sz$, we obtain $u=[b,z]\in U$, and hence $U=L$.
    For each $x\in E$, set
    \begin{equation*}
        U_x=\{u\in U\mid u^{\pi_y}=1\text{ for all $y\notin \{x,xz\}$}\}\cong D.
    \end{equation*}
    Then $U=\prod_{x\in S}U_x$ is a direct product, and $U_x^e=U_{xe}$ for all $x,e\in E$.
    In particular, $U_x=U_1^x$ for every $x\in E$.
    Let $U_1=T_1\times \cdots \times T_m$ be a direct product decomposition with $T_i\cong C_q$ for $1\leq i \leq m$.
    Then $U_x=T_1^x\times \cdots \times T_m^x$ for all $x\in E$.
    Since $J^z=J$ for every subgroup $J$ of $U$, it follows that
    \begin{equation*}
        \Omega=\{T_i^x\mid 1\leq i\leq m,\ x\in S\}=\{T_i^x\mid 1\leq i\leq m,\ x\in E\}
    \end{equation*}
    and $\langle z \rangle \leq N_E(T)$ for every $T\in \Omega$.
    Thus $\Omega$ is a set of $n$ cyclic subgroups of order $q$ on which $E$ acts, and $U=\prod_{T\in\Omega}T$ is a direct product.
    Let $T=T_i^x\in \Omega$ with $x\in S$, and suppose that $y\in E$ satisfies $T^y=T$.
    Then $T_i^x=T_i^{xy}$ and
    \begin{equation*}
        1\neq T\leq U_x\cap U_{xy},
    \end{equation*}
    which implies that $U_x=U_{xy}$ and hence $y\in \langle z\rangle$.
    Therefore, $N_E(T)=\langle z\rangle$ for every $T\in \Omega$.

    Since $U_1/\mho_1(U_1)\cong A$, there exists an epimorphism $\sigma:U_1\to A$.
    Every $u\in U$ has a unique decomposition $u=\prod_{x\in S}u_x$ with $u_x\in U_x$.
    Define a map $\alpha:U\to A$ by
    \begin{equation*}
        u^\alpha=\prod_{x\in S}u_x^{x^{-1}\sigma x}.
    \end{equation*}
    Then $\alpha$ is an epimorphism.
    For every $v\in U_1$, we have $v^{z\sigma}=(v^{-1})^\sigma=v^\sigma=v^{\sigma z}$.
    Thus $\sigma$ is a $\langle z\rangle$-homomorphism.
    For every $x\in E$, if $x\in S$, then $\alpha \vert_{U_x}=x^{-1}\sigma x$; if $x\in Sz$, then $\alpha \vert_{U_x}=\alpha \vert_{U_{xz}}=(xz)^{-1}\sigma(xz)=x^{-1}\sigma x$.
    Consequently, $\alpha \vert_{U_x}=x^{-1}\sigma x$ for every $x\in E$.
    Therefore, for every $u\in U$ and $e\in E$, we have
    \begin{equation*}
        u^{\alpha e}=\prod_{x\in S}u_x^{x^{-1}\sigma xe}=\prod_{x\in S}(u_x^e)^{(xe)^{-1}\sigma(xe)}=\prod_{x\in S}(u_x^e)^{\alpha}=u^{e\alpha}.
    \end{equation*}
    Hence $\alpha$ is an $E$-epimorphism.
\end{proof}

The next lemma constructs a Heisenberg $2$-group with the power properties needed for the counterexamples.

\begin{lemma}\label{lem:a-affine-lift}
    Let $E$ be a finite group with an involution $z\in Z(E)$.
    Assume that $E$ acts on a finite elementary abelian $2$-group $A$ such that $z$ acts trivially.
    Let $E$ act diagonally on $A\times A$.
    Let $\beta:A\times A\to\mathbb F_2$ be a nonzero $E$-invariant bilinear form.
    Suppose that $\psi:A\times A\to\mathbb F_2$ is a map satisfying
    \begin{equation}\label{eq:a-lift-compatibility}
        \psi(v,w)+\psi(v^b,w)+\psi(v,w^b)+\psi(v^b,w^b)=\beta([v,b],w)
    \end{equation}
    for all $v,w\in A$ and all $b\in E$ with $b^2=z$.
    Then for every $2$-power $q$ with $q\geq 4$, there exists a finite Heisenberg $2$-group $Q$ on which $E$ acts, admitting an $E$-epimorphism $\pi:Q\to A\times A$, such that the following hold:
    \begin{enumerate}
        \item\label{item:a-lift-exponents} $\exp Q=2q$.
        \item\label{item:a-lift-inside} For every $g\in Q$, we have $g^q=(gz)^q$.
        Furthermore, $o(g)=2q$ if and only if $\beta(g^\pi)=1$.
        \item\label{item:a-lift-outside} For all $g\in Q$ and $e\in E$ with $e^2=z$, we have $(ge)^q=1$.
    \end{enumerate}
\end{lemma}

\begin{proof}
    Fix a $2$-power $q$ with $q\geq 4$.
    By Lemma~\ref{lem:a-abelian-cover}, there exists a finite abelian $2$-group $U$ on which $E$ acts, admitting a direct product decomposition $U=D_1\times\cdots\times D_n$, where $D_i\cong C_q$ for all $1\leq i\leq n$ and $n=d(A)|E:\langle z\rangle|$.
    Furthermore, there exists an $E$-epimorphism $\alpha\colon U\to A$.
    Let $H$ and $K$ be two copies of $U$ with $E$-isomorphisms $\pi_H:U\to H$ and $\pi_K:U\to K$.
    Set $H_i=D_i^{\pi_H}$ and $K_i=D_i^{\pi_K}$ for all $1\leq i\leq n$.
    Then we have the direct product decompositions
    \begin{equation*}
        H=\prod_{i=1}^n H_i,
        \qquad
        K=\prod_{j=1}^n K_j,
    \end{equation*}
    with $H_i\cong K_i\cong C_q$ for all $1\leq i\leq n$.
    Since $\pi_H$ and $\pi_K$ are $E$-isomorphisms, the group $E$ acts on both $\{H_1,\ldots,H_n\}$ and $\{K_1,\ldots,K_n\}$, and $x^z=x^{-1}$ for every $x\in H\cup K$.
    The maps $\alpha_H=\pi_H^{-1}\alpha$ and $\alpha_K=\pi_K^{-1}\alpha$ are $E$-epimorphisms.

    \noindent\textbf{Step 1.}
    Set $T=H\otimes_{\mathbb Z}K$.
    Let $R=\mathcal H(\mu)$ be the Heisenberg group associated with the bilinear map
    \begin{equation*}
        \mu\colon H\times K\to T,\quad
        (h,k)\mapsto h\otimes k.
    \end{equation*}
    Identify $H, K$ and $T$ with their natural images in $R$, and set $W=[H,K]$.
    Then the following hold.
    \begin{enumerate}
        \item The group $R$ is a finite $2$-group on which $E$ acts, with $H$ and $K$ as $E$-invariant subgroups.
        For every $x\in H\cup K$, we have $x^z=x^{-1}$.
        Moreover, every element of $R$ can be written uniquely as $hkw$ with $h\in H$, $k\in K$ and $w\in W$.
        \item We have $W\leq Z(R)$ and $z\in C_E(W)$.
        Furthermore, $W$ is the direct product of the subgroups $W_{ij}$, where $W_{ij}=[H_i,K_j]\cong C_q$ for all $1\leq i,j\leq n$.
        \item The group $E$ acts on $\{W_{ij}\mid 1\leq i,j\leq n\}$ and $N_E(W_{ij})=\langle z\rangle$ for all $1\leq i,j\leq n$.
    \end{enumerate}

    Let $E$ act on $T$ via $(h\otimes k)^e=h^e\otimes k^e$ for all $e\in E$, $h\in H$, and $k\in K$.
    It follows from~\cite{huppertFiniteGroups2025}*{Chapter~V, Lemmas~9.4 and~25.9(c)} that
    \begin{equation*}
        T\cong
        \prod_{1\leq i,j\leq n}
        (H_i\otimes_{\mathbb Z}K_j)
    \end{equation*}
    with $H_i\otimes_{\mathbb Z}K_j\cong C_q$ for all $1\leq i,j\leq n$.
    Therefore $T$ is a finite abelian $2$-group, and hence $R$ is a finite $2$-group.
    Furthermore, $E$ acts on $R$ by automorphisms via $(h,k,t)^e=(h^e,k^e,t^e)$ for $e\in E$ and $(h,k,t)\in H\times K\times T$, as $(h^e,k^e)^\mu=(h,k)^{\mu e}$.
    Then $H$, $K$ and $T$ are $E$-invariant subgroups of $R$, with $x^z=x^{-1}$ for all $x\in H\cup K$.

    For $1\leq i,j\leq n$, we regard each $H_i\otimes_{\mathbb Z}K_j$ as a subgroup of $T$ via the natural embedding.
    Since $T$ is abelian, it follows from the multiplication in $R$ that $T\leq Z(R)$.
    Moreover, we have $[k,h]=h\otimes k$ for all $h\in H$ and $k\in K$, which implies that $W=[H,K]=T$ and $W_{ij}=[H_i,K_j]=H_i\otimes_{\mathbb Z}K_j$ for all $1\leq i,j\leq n$.
    Hence $W=\prod_{1\leq i,j\leq n}W_{ij}$ is a direct product with $W_{ij}\cong C_q$ for all $1\leq i,j\leq n$, and the construction of $R$ shows that every element of $R$ has a unique expression $hkw$ with $h\in H$, $k\in K$ and $w\in W$.

    Let $w=[h,k]\in W$ with $h\in H$ and $k\in K$.
    Since $[h,k]\in Z(R)$, we have
    \begin{equation*}
        w^z=[h,k]^z=[h^{-1},k^{-1}]=(hk)[h,k](hk)^{-1}=[h,k]=w,
    \end{equation*}
    and hence $z$ acts trivially on $W=\langle [h,k]\mid h\in H,\ k\in K\rangle$, which gives $z\in C_E(W)$.
    For $1\leq i,j\leq n$ and $e\in E$, write $D_i^e=D_s$ and $D_j^e=D_t$ for some $1\leq s,t\leq n$.
    Since $\pi_H$ and $\pi_K$ are $E$-isomorphisms, it follows from
    \begin{equation*}
        W_{ij}^e=[H_i^e,K_j^e]=[D_i^{\pi_H e},D_j^{\pi_K e}]=[D_s^{\pi_H},D_t^{\pi_K}]=[H_s,K_t]=W_{st}
    \end{equation*}
    that $E$ acts on $\{W_{ij}\mid 1\leq i,j\leq n\}$.
    If $e\in N_E(W_{ij})$, then $W_{ij}=W_{st}$, forcing $i=s$ and $j=t$.
    Lemma~\ref{lem:a-abelian-cover}\textup{(\ref{item:a-abelian-cover-stabilizer})} gives $e\in N_E(D_i)=\langle z\rangle$.
    Therefore $N_E(W_{ij})\leq\langle z\rangle$, and hence $N_E(W_{ij})=\langle z\rangle$ since $z\in C_E(W)$.

    \noindent\textbf{Step 2.}
    The group $R$ has class at most $2$.
    Let $r=hkw\in R$ with $h\in H$, $k\in K$ and $w\in W$.
    Then $r^q=(rz)^q=[k,h]^{q/2}$.
    Let $e\in E$ satisfy $e^2=z$, and set $d=[k,hh^e]$.
    Then
    \begin{equation*}
        (re)^q=(ww^e)^{q/2}(dd^e)^{-q/4}.
    \end{equation*}

    By Step 1, we have $W\leq Z(R)$ and $R=HKW$.
    Set $\bar{R}=R/W$, $\bar{H}=HW/W$ and $\bar{K}=KW/W$.
    Then $\bar{R}=\bar{H}\bar{K}$.
    Since $H$ and $K$ are abelian and $[\bar{H},\bar{K}]=[H,K]W/W=1$, it follows that $\bar{R}$ is abelian.
    Therefore $R'\leq W\leq Z(R)$, and so $R$ has class at most $2$.
    Moreover, we have $h^q=k^q=w^q=1$ because $\exp H=\exp K=\exp W=q$.
    Hence
    \begin{equation*}
        r^q=(hkw)^q=(hk)^q w^q=h^q k^q [k,h]^{\binom{q}{2}}.
    \end{equation*}
    Since $\binom{q}{2}\equiv q/2\pmod q$, we obtain $r^q=[k,h]^{q/2}$.
    Set $u=rr^z$.
    It follows from Step 1 that
    \begin{equation*}
        u=(hkw)(hkw)^z=(hkw)(h^{-1}k^{-1}w)=w^2(hk)[h,k](hk)^{-1}=w^2[h,k]\in W.
    \end{equation*}
    As $z=z^{-1}$, we have $(rz)^2=rr^z=u$.
    Since $w^q=[k,h]^q=1$, we obtain
    \begin{equation*}
        (rz)^q=u^{q/2}=w^q[h,k]^{q/2}=[k,h]^{-q/2}=[k,h]^{q/2}=r^q.
    \end{equation*}
    
    We now compute $(re)^4$.
    Since $e^{-1}=ze$ and $r^z=r^{-1}u$, we have $r^{e^{-1}}=(r^e)^{-1}u^e$.
    Note that $(re)^2=rr^{e^{-1}}z$ and $u,u^e\in Z(R)$.
    Therefore
    \begin{equation*}
        (re)^4=rr^{e^{-1}}r^zr^e=uu^e r(r^e)^{-1}r^{-1}r^e=uu^e[r,r^e]^{-1}.
    \end{equation*}
    Since $H$ and $K$ are abelian, it follows from $W\leq Z(R)$ that
    \begin{equation*}
        [r,r^e]=[hkw,h^ek^ew^e]=[h,k^e][k,h^e].
    \end{equation*}
    Furthermore, we have $d=[k,h][k,h^e]$.
    Since $h^{e^2}=h^{-1}$, it follows that $d^e=[k^e,h^e][h,k^e]$.
    Thus
    \begin{equation*}
        dd^e=[k,h][k^e,h^e][r,r^e],
    \end{equation*}
    so $u=w^2[h,k]$ gives
    \begin{equation*}
        (re)^4=uu^e[k,h][k^e,h^e](dd^e)^{-1}=(ww^e)^2(dd^e)^{-1}.
    \end{equation*}
    Consequently, we obtain
    \begin{equation*}
        (re)^q=((re)^4)^{q/4}=(ww^e)^{q/2}(dd^e)^{-q/4}.
    \end{equation*}

    \noindent\textbf{Step 3.}
    Let $\sigma_H\colon R\to H$ and $\sigma_K\colon R\to K$ be the natural projections.
    The group $W$ has an $E$-invariant subgroup $N$ such that the following hold:
    \begin{enumerate}
        \item\label{item:step3-power-criterion} For every $r\in R$, we have $r^q\in N$ if and only if $\beta(r^{\sigma_H\alpha_H},r^{\sigma_K\alpha_K})=0$.
        \item\label{item:step3-coset-power} $(re)^q\in N$ for every $r\in R$ and every $e\in E$ with $e^2=z$.
    \end{enumerate}

    Set
    \begin{align*}
        X &= \{r^q\mid r\in R,\ \beta(r^{\sigma_H\alpha_H},r^{\sigma_K\alpha_K})=0\},\\
        Y &= \{(re)^q \mid r\in R,\ e\in E,\ e^2=z\}.
    \end{align*}
    Let $N=\langle X, Y\rangle$.
    Since $\sigma_H$, $\sigma_K$, $\alpha_H$ and $\alpha_K$ are $E$-homomorphisms and $\beta$ is $E$-invariant, the set $X$ is $E$-invariant.
    For every $g\in E$, $r\in R$ and $e\in E$ with $e^2=z$, we have $((re)^q)^g=(r^ge^g)^q$ and $(e^g)^2=(e^2)^g=z$.
    Thus $Y$ is also $E$-invariant.
    Write $q=2^{f+2}$ with $f\geq 0$, and set $W_*=\mho_f(W)$.
    Step 2 yields $X\cup Y\subseteq W_*$, and then $N\leq W_*$.
    Hence $N$ is an $E$-invariant subgroup of $W$.
    Write $r=hkw\in R$ with $h\in H$, $k\in K$ and $w\in W$.
    It remains to show that $r^q\notin N$ whenever $\beta(h^{\alpha_H},k^{\alpha_K})=1$.

    By Step 1,
    \begin{equation*}
        W_*=\mho_f (\prod_{1\leq i,j\leq n} W_{ij})=\prod_{1\leq i,j\leq n}\mho_f(W_{ij})
    \end{equation*}
    is a direct product of cyclic groups of order $4$.
    Moreover, the action of $E$ on $\{W_{ij}\mid 1\leq i,j\leq n\}$ induces an action of $E$ on $\{\mho_f(W_{ij})\mid 1\leq i,j\leq n\}$.
    Let $1\leq i,j\leq n$ and $e\in E$.
    Then
    \begin{equation*}
        \mho_f(W_{ij})^e=\mho_f(W_{ij}^e)\cong C_4.
    \end{equation*}
    If $e\in N_E(W_{ij})$, then $\mho_f(W_{ij})^e=\mho_f(W_{ij})$, and hence $ N_E(W_{ij})\leq N_E(\mho_f(W_{ij}))$.
    If $e\in N_E(\mho_f(W_{ij}))$, then $\mho_f(W_{ij})=\mho_f(W_{ij}^e)$, which gives
    \begin{equation*}
        1\neq \mho_f(W_{ij})\leq W_{ij}\cap W_{ij}^e.
    \end{equation*}
    This implies $W_{ij}^e=W_{ij}$, and therefore $e\in N_E(W_{ij})$.
    Hence $N_E(\mho _f(W_{ij}))=N_E(W_{ij})=\langle z\rangle$.
    We may choose generators $w_{ij}$ of $\mho_f(W_{ij})$ for $1\leq i,j\leq n$ such that
    \begin{equation*}
        W_*=\prod_{1\leq i,j\leq n}\langle w_{ij}\rangle
    \end{equation*}
    and $E$ acts on $\{w_{ij}\mid 1\leq i,j\leq n\}$.
    For $1\leq i\leq n$, write $D_i=\langle u_i\rangle$.
    Then $H_i=\langle h_i\rangle$ and $K_i=\langle k_i\rangle$, where $h_i=u_i^{\pi_H}$ and $k_i=u_i^{\pi_K}$.
    Define a homomorphism $\lambda\colon W_*\to\mathbb Z/4\mathbb Z$ by
    \begin{equation}\label{eq:lambda-on-generators}
        w_{ij}^{\lambda}=\beta(u_i^\alpha,u_j^\alpha)+2\psi(u_i^\alpha,u_j^\alpha)
    \end{equation}
    for all $1\leq i,j\leq n$, where the values of $\beta$ and $\psi$ are read as $0$ or $1$ in $\mathbb Z/4\mathbb Z$.
    Fix $1\leq i,j\leq n$.
    For any $x\in H_i$ and $y\in K_j$, write $x=h_i^s$ and $y=k_j^t$ for some integers $s$ and $t$.
    Since $R$ has class at most $2$, we have $[x,y]=[h_i,k_j]^{st}$.
    Hence $W_{ij}=[H_i,K_j]=\langle[k_j,h_i]\rangle$, and therefore $\mho_f(W_{ij})=\langle [k_j,h_i]^{q/4} \rangle$, which yields $[k_j,h_i]^{q/2}=w_{ij}^2$.
    Thus we have
    \begin{equation}\label{eq:lambda-on-commutators}
        ([k_j,h_i]^{q/2})^\lambda=2w_{ij}^\lambda=2\beta(u_i^\alpha,u_j^\alpha)+4\psi(u_i^\alpha,u_j^\alpha)=2\beta(u_i^\alpha,u_j^\alpha).
    \end{equation}
    Now for every $h\in H$ and $k\in K$, write $h=\prod_{i=1}^{n}h_i^{s_i}$ and $k=\prod_{j=1}^{n}k_j^{t_j}$, where $s_i$ and $t_j$ are integers.
    Then
    \begin{equation}\label{eq:lambda-on-commutators-product}
        [k,h]^{q/2}=\prod_{1\leq i,j \leq n} ([k_j,h_i]^{q/2})^{s_i t_j}\in W_*.
    \end{equation}
    It follows from~\eqref{eq:lambda-on-commutators} and~\eqref{eq:lambda-on-commutators-product} that
    \begin{equation}\label{eq:lambda-on-commutators-sum}
        ([k,h]^{q/2})^\lambda =\sum_{1\leq i,j \leq n} 2 s_i t_j \beta(u_i^\alpha,u_j^\alpha)=2\beta(h^{\alpha_H},k^{\alpha_K}).
    \end{equation}
    For every $x\in X$, choose $r\in R$ with $x=r^q$ and $\beta(r^{\sigma_H\alpha_H},r^{\sigma_K\alpha_K})=0$.
    By Step 2, we have
    \begin{equation*}
        x^\lambda=([r^{\sigma_K},r^{\sigma_H}]^{q/2})^\lambda=2\beta(r^{\sigma_H\alpha_H},r^{\sigma_K\alpha_K})=0.
    \end{equation*}
    Hence $X\subseteq \ker \lambda$.
    We next show that $Y\subseteq \ker \lambda$.

    Let $r_0=h_0k_0w_0\in R$ with $h_0\in H$, $k_0\in K$ and $w_0\in W$, and let $e_0\in E$ satisfy $e_0^2=z$.
    Set $d_0=[k_0,h_0h_0^{e_0}]$.
    By Step 2, we have
    \begin{equation*}
        (r_0e_0)^q=(w_0w_0^{e_0})^{q/2}(d_0d_0^{e_0})^{-q/4}.
    \end{equation*}
    Since $W=[H,K]$ is abelian, it follows that
    \begin{equation*}
        \mho_1(W_*)=\mho_{f+1}(W)
        =\langle [k,h]^{q/2}\mid h\in H,\ k\in K\rangle.
    \end{equation*}
    For every $h\in H$, $k\in K$ and $g\in E$, we have
    \begin{equation*}
        \bigl([k,h]^{q/2}\bigr)^{g\lambda}
        =\bigl([k^g,h^g]^{q/2}\bigr)^\lambda
        =2\beta\bigl((h^{\alpha_H})^g,(k^{\alpha_K})^g\bigr)
        =2\beta(h^{\alpha_H},k^{\alpha_K})
        =\bigl([k,h]^{q/2}\bigr)^\lambda.
    \end{equation*}
    Hence $c^{g\lambda}=c^\lambda$ for every $c\in\mho_1(W_*)$ and $g\in E$.
    As $w_0^{q/2}=(w_0^{q/4})^2\in \mho_1(W_*)$, we obtain
    \begin{equation*}
        \bigl((w_0w_0^{e_0})^{q/2}\bigr)^\lambda
        =(w_0^{q/2})^\lambda+(w_0^{q/2})^{e_0\lambda}
        =2(w_0^{q/2})^\lambda
        =4(w_0^{q/4})^\lambda
        =0.
    \end{equation*}
    For $1\leq i,j\leq n$, set $a_{ij}=[k_j,h_i]^{q/4}$ and $b_{ij}=[k_j,h_i^{e_0}]^{q/4}$.
    Write $v=u_i^\alpha$ and $y=u_j^\alpha$.
    Since $\mho_f(W_{ij})=\langle a_{ij}\rangle=\langle w_{ij}\rangle \cong C_4$, write $a_{ij}=w_{ij}^m$ for some odd integer $m$.
    Write $H_i^{e_0}=H_s$ and $K_j^{e_0}=K_t$ for $1\leq s,t\leq n$, so $w_{ij}^{e_0}=w_{st}$.
    Then $u_i^{e_0}$ and $u_j^{e_0}$ generate $D_s$ and $D_t$, respectively.
    Since $A$ has exponent $2$ and $\alpha$ is an $E$-homomorphism, it follows that $u_s^\alpha=(u_i^{e_0})^\alpha=v^{e_0}$ and $u_t^\alpha=(u_j^{e_0})^\alpha=y^{e_0}$.
    By~\eqref{eq:lambda-on-generators} and the $E$-invariance of $\beta$, we obtain $(w_{ij}^{e_0})^\lambda=w_{st}^\lambda=\beta(v,y)+2\psi(v^{e_0},y^{e_0})$, and hence
    \begin{align*}
        (a_{ij}a_{ij}^{e_0})^\lambda
        &=m\bigl(w_{ij}^\lambda+(w_{ij}^{e_0})^\lambda\bigr)\\
        &=2m\bigl(\beta(v,y)+\psi(v,y)+\psi(v^{e_0},y^{e_0})\bigr)\\
        &=2\bigl(\beta(v,y)+\psi(v,y)+\psi(v^{e_0},y^{e_0})\bigr).
    \end{align*}
    As $e_0^2=z$ acts trivially on $A$, replacing $h_i$ by $h_i^{e_0}$ in the preceding calculation gives
    \begin{equation*}
        (b_{ij}b_{ij}^{e_0})^\lambda
        =2\bigl(\beta(v^{e_0},y)+\psi(v^{e_0},y)+\psi(v,y^{e_0})\bigr).
    \end{equation*}
    Since $\beta(v,y)+\beta(v^{e_0},y)=\beta([v,e_0],y)$ in $\mathbb F_2$, it follows from~\eqref{eq:a-lift-compatibility} that
    \begin{align*}
        \bigl(a_{ij}a_{ij}^{e_0}b_{ij}b_{ij}^{e_0}\bigr)^\lambda
        &=(a_{ij}a_{ij}^{e_0})^\lambda+(b_{ij}b_{ij}^{e_0})^\lambda\\
        &=2\bigl(\beta([v,e_0],y)+\psi(v,y)+\psi(v^{e_0},y)+\psi(v,y^{e_0})+\psi(v^{e_0},y^{e_0})\bigr)\\
        &=0.
    \end{align*}
    Write $h_0=\prod_{1\leq i\leq n} h_i^{s_i}$ and $k_0=\prod_{1\leq j\leq n} k_j^{t_j}$ with $s_i,t_j\in\mathbb Z$.
    Since $R$ has class at most $2$, we have
    \begin{equation*}
        d_0^{q/4}=[k_0,h_0h_0^{e_0}]^{q/4}
        =\prod_{1\leq i,j\leq n}(a_{ij}b_{ij})^{s_it_j}.
    \end{equation*}
    Hence
    \begin{equation*}
        \bigl((d_0d_0^{e_0})^{q/4}\bigr)^\lambda
        =\sum_{1\leq i,j\leq n}s_it_j
            \bigl(a_{ij}a_{ij}^{e_0}b_{ij}b_{ij}^{e_0}\bigr)^\lambda
        =0.
    \end{equation*}
    Therefore
    \begin{equation*}
        ((r_0e_0)^q)^{\lambda}=((w_0w_0^{e_0})^{q/2})^{\lambda}-((d_0d_0^{e_0})^{q/4})^\lambda=0,
    \end{equation*}
    and hence $Y\subseteq\ker\lambda$, forcing $N\leq\ker\lambda$.
    For every $r=hkw\in R$ with $h\in H$, $k\in K$ and $w\in W$, we have $r^q=[k,h]^{q/2}\in W_*$ by Step 2.
    It follows from~\eqref{eq:lambda-on-commutators-sum} that $(r^q)^\lambda=2\beta(h^{\alpha_H},k^{\alpha_K})$.
    If $\beta(h^{\alpha_H},k^{\alpha_K})=1$, then $(r^q)^\lambda\neq 0$, implying $r^q\notin N$.

    \noindent\textbf{Step 4.}
    The group $Q=R/N$ satisfies the conclusions of the lemma.

    Let $\tau\colon W\to W/N$ be the natural epimorphism and set $\rho=\mu\tau$.
    Then $\rho\colon H\times K\to W/N$ is bilinear.
    Since $\rho(h,k)=\mu(h,k)N$, the map $\sigma\colon R\to\mathcal H(\rho)$ given by $(h,k,w)\mapsto(h,k,wN)$ is an epimorphism with kernel $N$.
    Hence $Q=R/N\cong\mathcal H(\rho)$, so $Q$ is a finite Heisenberg $2$-group.
    Since $N$ is $E$-invariant by Step 3, it follows that $E$ acts on $Q$.
    Let $\pi\colon Q\to A\times A$ be the map given by $(rN)^\pi=(r^{\sigma_H\alpha_H},r^{\sigma_K\alpha_K})$ for $r\in R$.
    Then $\pi$ is an $E$-epimorphism.

    Let $g=rN\in Q$.
    Step 2 yields
    \begin{equation*}
        g^q=r^qN=(rz)^qN=(gz)^q
    \end{equation*}
    and $g^{2q}=1$, which shows that $\exp Q\leq 2q$.
    By Step 3\textup{(\ref{item:step3-power-criterion})}, $g^q=1$ if and only if $\beta(g^\pi)=0$.
    Thus $o(g)=2q$ if and only if $\beta(g^\pi)=1$.
    It follows from Step 3\textup{(\ref{item:step3-coset-power})} that $(ge)^q=1$ for every $e\in E$ with $e^2=z$.
    Since $\beta$ is nonzero and $\pi$ is surjective, there exists $x\in Q$ such that $o(x)=2q$, and hence $2q\leq\exp Q$.
    Therefore $\exp Q=2q$.
\end{proof}

To apply Lemma~\ref{lem:a-affine-lift} in the proof of Theorem~\ref{thm:counterexample}, we need a bilinear form $\beta$ and a map $\psi$ satisfying~\eqref{eq:a-lift-compatibility}.
We also need the orbit of each pair $(v,w)$ with $\beta(v,w)=1$ to generate the entire additive group under the diagonal action.

\begin{lemma}\label{lem:a-field}
    Let $\mathbb F$ be a finite field of order $2^f$ for some positive integer $f$.
    Set $V=\mathbb F^2$ and $H=\operatorname{SL}_2(2^f)$.
    Let $H$ act diagonally on $V\times V$ by $(v,w)^h=(vh,wh)$.
    Then there exist a nonzero $H$-invariant $\mathbb F_2$-bilinear form $\beta$ on $V$ and a map $\psi:V\times V\to\mathbb{F}_2$ such that for all $v,w\in V$, the following hold:
    \begin{enumerate}
        \item\label{item:a-field-identity} If $h\in H$ satisfies $h^2=1$, then
        \begin{equation*}
            \psi(v,w)+\psi(v^h,w)+\psi(v,w^h)+\psi(v^h,w^h)=\beta(v^h-v,w).
        \end{equation*}
        \item\label{item:a-field-orbit} If $\beta (v,w)=1$, then
        \begin{equation*}
            V\times V=\langle (v,w)^h\mid h\in H\rangle.
        \end{equation*}
    \end{enumerate}
\end{lemma}

\begin{proof}
    Let $\operatorname{Tr}\colon\mathbb F\to\mathbb F_2$ be the absolute trace \cite{lidlFiniteFields1983}*{Definition~2.22}.
    Thus $\operatorname{Tr}(x)=\sum_{i=0}^{f-1}x^{2^i}$ for every $x\in\mathbb F$.
    By~\cite{lidlFiniteFields1983}*{Theorem~2.23}, $\operatorname{Tr}$ is a surjective $\mathbb F_2$-linear map.
    For each $v\in V$, write $v=(v_1,v_2)$ with $v_1,v_2\in\mathbb F$.
    Define $\Delta\colon V\times V\to\mathbb F$ by $(v,w)\mapsto v_1w_2+v_2w_1$.
    Then $\Delta$ is a surjective $\mathbb F$-bilinear form on $V$, and since
    \begin{equation*}
        \Delta(v^h,w^h)
        =\det\left(\begin{pmatrix}v_1&v_2\\ w_1&w_2\end{pmatrix}h\right)
        =\det \begin{pmatrix} v_1&v_2\\ w_1&w_2\end{pmatrix}\cdot \det(h)
        =\Delta(v,w)
    \end{equation*}
    for every $v,w\in V$ and $h\in H$, it follows that $\Delta$ is $H$-invariant.
    Set $\beta=\Delta\operatorname{Tr}$.
    Then $\beta$ is a nonzero $H$-invariant $\mathbb F_2$-bilinear form on $V$.

    To prove \textup{(\ref{item:a-field-identity})}, define $\psi\colon V\times V\to\mathbb F_2$ by $(v,w)\mapsto\operatorname{Tr}(v_1w_2\Delta(v,w))$.
    Let $h\in H$ satisfy $h^2=1$.
    Since $h=h^{-1}$ and $(h-1)^2=0$, we have
    \begin{equation*}
        h=\begin{pmatrix}a+1&b\\c&a+1\end{pmatrix}
    \end{equation*}
    with $a,b,c\in\mathbb F$ and $bc=a^2$.
    For $v,w\in V$, set $\eta=\Delta(v^h-v,w)$.
    Then $v^h-v=(av_1+cv_2, bv_1+av_2)$, and therefore
    \begin{equation*}
        \Delta(v^h-v,w)
        =(av_1+cv_2)w_2+(bv_1+av_2)w_1
        =a\Delta(v,w)+bv_1w_1+cv_2w_2.
    \end{equation*}
    Since $bc=a^2$, we have
    \begin{equation*}
        (v^h-v)_1(w^h-w)_2
        =(av_1+cv_2)(bw_1+aw_2)=a\eta.
    \end{equation*}
    Furthermore, $(v^h)_1w_2+v_1(w^h)_2=bv_1w_1+cv_2w_2=\eta+a\Delta(v,w)$, and the $H$-invariance and bilinearity of $\Delta$ give 
    \begin{equation*}
        \Delta(v^h,w)=\Delta(v^{h^2},w^h)=\Delta(v,w^h)=\eta + \Delta (v,w).
    \end{equation*}
    Then
    \begin{equation*}
        \sum_{i,j=0}^1 (v^{h^i})_1(w^{h^j})_2\Delta(v^{h^i},w^{h^j})=a\eta\Delta(v,w)+\eta\bigl(\eta+a\Delta(v,w)\bigr)=\eta^2.
    \end{equation*}
    It follows from \cite{lidlFiniteFields1983}*{Theorem~2.23} that
    \begin{equation*}
        \sum_{i,j=0}^1 \psi (v^{h^i},w^{h^j})=\operatorname{Tr}(\eta^2)=\operatorname{Tr}(\eta)=\beta(v^h-v,w).
    \end{equation*}

    For \textup{(\ref{item:a-field-orbit})}, suppose that $\beta(v,w)=1$.
    Then $\Delta(v,w)\ne 0$, and therefore $v,w$ form a basis of $V$ over $\mathbb F$.
    Set $U=\langle (v,w)^h\mid h\in H\rangle$.
    Let $g\in \operatorname{GL}_2(2^f)$ satisfy $v^g=v$ and $w^g=v+w$.
    Hence $\det g=1$, so $g\in H$.
    Thus $(0,v)=(v,w)^g-(v,w)\in U$.
    Similarly, we have $(w,0)\in U$.
    Since $U$ is $H$-invariant and $H$ acts transitively on $V\setminus \{0\}$, both $\{0\}\times V$ and $V\times \{0\}$ are contained in $U$.
    Therefore, $U=V\times V$.
\end{proof}

\begin{proof}[Proof of Theorem~\ref{thm:counterexample}]
    Fix a $2$-power $q\geq 4$.
    Let $H=\operatorname{SL}_2(4)$ act naturally on $A=\mathbb F_4^2$ and diagonally on $A\times A$.
    Take the nonzero $H$-invariant $\mathbb F_2$-bilinear form $\beta$ on $A$ and the map $\psi\colon A\times A\to\mathbb F_2$ from Lemma~\ref{lem:a-field}.
    Let $E=\operatorname{SL}_2(5)$ and $z$ its unique involution.
    Fix an isomorphism $\sigma \colon E/\langle z\rangle\cong H$ (see~\cite{huppertFiniteGroups2025}*{Chapter~II, Theorem~6.14(3)}), and for each $e\in E$, write $\bar{e}=e \langle z\rangle$.
    Then $E$ acts on $A$ by $x^e=x^{\sigma (\bar{e})}$ for all $x\in A$ and $e\in E$.
    Hence $z$ acts trivially on $A$, and $\beta$ is $E$-invariant.
    If $e\in E$ satisfies $e^2=z$, then Lemma~\ref{lem:a-field}\textup{(\ref{item:a-field-identity})} gives
    \begin{equation*}
        \psi(v,w)+\psi(v^e,w)+\psi(v,w^e)+\psi(v^e,w^e)=\beta(v^e-v,w)
    \end{equation*}
    for all $v,w\in A$.
    By Lemma~\ref{lem:a-affine-lift}, there is a finite Heisenberg $2$-group $Q$ of exponent $2q$ on which $E$ acts, together with an $E$-epimorphism $\pi\colon Q\to A\times A$.
    Set $G=Q\rtimes E$, so $Q\unlhd G$ and $G/Q\cong E$.

    We first compute the exponent of $G$ and show that every element of order $2q$ lies in $Q\langle z\rangle$.
    Set $P=Q\langle z\rangle$, so $P$ is a normal $2$-subgroup of $G$.
    By Lemma~\ref{lem:a-affine-lift}\textup{(\ref{item:a-lift-inside})}, we have $(gz)^{2q}=((gz)^q)^2=g^{2q}=1$ for every $g\in Q$.
    Since every element of $P$ has the form $g$ or $gz$ with $g\in Q$, it follows that $\exp P$ divides $2q$.
    Thus $\exp P=\exp Q=2q$.
    Let $x=ge\in G\setminus P$ be a $2$-element with $g\in Q$ and $e\in E$.
    As $G/P\cong H\cong A_5$, we obtain $(xP)^2=(eP)^2=P$, and thus $e^2\in P\cap E=\langle z\rangle$.
    Since $e\notin\langle z\rangle$ and $z$ is the unique involution of $E$, we have $e^2=z$.
    Lemma~\ref{lem:a-affine-lift}\textup{(\ref{item:a-lift-outside})} now gives $x^q=1$, so every $2$-element outside $P$ has order dividing $q$.
    Hence $\exp_2 G=2q$.
    As $G/P\cong A_5$ and $P$ is a $2$-group, we obtain $\exp G=30q$.

    Let $S\leq G$ satisfy $\exp S=30q$.
    We show that $d(S)\geq 3$.
    Since $S\cap P$ is a $2$-group, it follows that $15$ divides $|SP/P|$.
    As $G/P\cong A_5$ has no proper subgroup of order divisible by $15$, we obtain $SP=G$.
    Set $L=(A\times A)\rtimes H$.
    By~\cite{detomiCoprimeInvariableGeneration2015}*{Proposition~3.2}, we have $d(L)=3$.
    Define $\varphi\colon G\to L$ by $(ge)^\varphi=g^\pi(\bar e)^\sigma$ for $g\in Q$ and $e\in E$.
    Since $\pi$ is an $E$-epimorphism, $\varphi$ is an epimorphism.
    In particular, $P^\varphi=A\times A$, so $L=(SP)^\varphi=S^\varphi(A\times A)$.
    Choose $x\in S$ with $o(x)=2q$.
    Then $x\in P$, and therefore $x^\varphi \in A\times A$.
    Write $x=gz^i$ with $g\in Q$ and $0\leq i\leq 1$, so $x^\varphi=g^\pi$.
    By Lemma~\ref{lem:a-affine-lift}\textup{(\ref{item:a-lift-inside})}, we have $g^q=x^q\ne 1$, so $o(g)=2q$ and $\beta(g^\pi)=1$.
    Note that $L=(A\times A)S^\varphi=(A\times A)H$.
    For each $h\in H$, write $h=vt$ with $v\in A\times A$ and $t\in S^\varphi$.
    Since $A\times A$ is abelian, we have
    \begin{equation*}
        (g^\pi)^h=(g^\pi)^{vt}=(g^\pi)^t\in S^\varphi.
    \end{equation*}
    Lemma~\ref{lem:a-field}\textup{(\ref{item:a-field-orbit})} gives $A\times A=\langle (g^\pi)^h \mid h\in H \rangle\leq S^\varphi$, implying $S^\varphi=L$.
    Therefore $d(S)\geq d(L)=3$, and then $G\notin\mathcal T$.
\end{proof}

\section{Crown-based powers and orders of $p$-elements}
\label{sec:preliminaries}

In this section we study the elements of prime-power order in a minimal exponent group $M$ with $d(M)=3$.
For some prime $p$, we find a $p$-subgroup of $M$ with exponent $\exp_p M$ that can be generated without elements of that order (see Proposition~\ref{prop:critical-sylow}).
The key is to control how elements of $M$ of order $\exp_p M$ map to a suitable quotient.
We choose a quotient $X$ of $M$ of minimal order with $d(X)>2$.
Thus $d(X)=3$, whereas $d(X/N)\leq 2$ for every non-trivial normal subgroup $N$ of $X$.
A structure theorem of Dalla Volta and Lucchini~\cite{voltaFiniteGroupsThat1998}*{Theorem~1.4} shows that $X$ is a crown-based power.

Let $L$ be a finite group with a unique minimal normal subgroup $A$ and trivial Frattini subgroup $\Phi(L)$.
For a positive integer $t$, the \emph{crown-based power} of $L$ of size $t$ is the subgroup
\begin{equation*}
    L_t=\{(\ell_1,\ldots,\ell_t)\in L^t\mid \ell_1A=\cdots=\ell_tA\}.
\end{equation*}
Such a group $L$ is called \emph{monolithic primitive}~(see \cite{detomiProbabilisticGenerationFinite2013a}*{Introduction}).

\begin{lemma}\label{lem:crown-reduction}
    Let $X$ be a finite group with $d(X)>2$, and suppose $d(X/N)\leq 2$ for every non-trivial normal subgroup $N$ of $X$.
    Then there exist a monolithic primitive group $L$ and a positive integer $t$ such that $X\cong L_t$, where $L_t$ is the crown-based power of $L$ of size $t$.
    Moreover, $d(L/A)\leq 2$ for the unique minimal normal subgroup $A$ of $L$, and the following hold:
    \begin{enumerate}
        \item If $A$ is abelian, then $A$ has a complement $H$ in $L$. 
        Furthermore, the conjugation action of $H$ on $A$ is faithful and irreducible.
        In this case, $L_t\cong A^t\rtimes H$, where $H$ acts diagonally on $A^t$.
        \item If $A$ is non-abelian, then $L_t$ has socle $A^t$, and $C_{L_t}(A^t)=1$.
    \end{enumerate}
\end{lemma}

\begin{proof}
    By the crown-based power reduction of Dalla Volta and Lucchini (see~\cite{detomiCoprimeInvariableGeneration2015}*{Section~2}), $X$ has such a quotient $L_t$ satisfying $d(L_t)=d(X)>d(L/A)$.
    Since every proper quotient of $X$ is $2$-generated whereas $d(X)>2$, the quotient map $X\to L_t$ is an isomorphism, and $d(L/A)\leq 2$.

    Assume first that $A$ is abelian.
    Then $A$ is an elementary abelian $p$-group for some prime $p$.
    Since $\Phi(L)=1$, there exists a maximal subgroup $H$ of $L$ not containing $A$, so $L=AH$.
    Because $A$ is abelian, $A\cap H$ is normal in $L$, and the minimality of $A$ gives $A\cap H=1$.
    By the minimality of $A$ in $L$, the conjugation action of $H$ on $A$ is irreducible.
    Moreover, $C_H(A)$ is normal in $L$ and satisfies $C_H(A)\cap A=1$; since $A$ is the unique minimal normal subgroup of $L$, we obtain $C_H(A)=1$, so the action of $H$ on $A$ is faithful.
    The decomposition $L_t=A^t\rtimes H$ then follows from the definition of $L_t$.

    Suppose now that $A$ is non-abelian.
    Then $C_L(A)$ is normal in $L$ with $C_L(A)\cap A=Z(A)=1$, and the uniqueness of the minimal normal subgroup $A$ yields $C_L(A)=1$.
    Since each coordinate projection $L_t\to L$ is surjective, each coordinate copy of $A$ is a minimal normal subgroup of $L_t$.
    Any element of $C_{L_t}(A^t)$ has every coordinate in $C_L(A)=1$, so $C_{L_t}(A^t)=1$.
    If a minimal normal subgroup of $L_t$ is not contained in $A^t$, then it intersects $A^t$ trivially and therefore centralizes $A^t$, a contradiction.
    Hence the socle of $L_t$ is $A^t$.
\end{proof}

Elements $x_1,\ldots,x_k$ of a finite group $G$ invariably generate $G$ if $\langle x_1^{g_1},\ldots,x_k^{g_k}\rangle=G$ for all $g_1,\ldots,g_k\in G$.
A group is coprimely invariably generated if it has an invariable generating set whose elements have pairwise coprime orders (see~\cite{detomiCoprimeInvariableGeneration2015}*{Definition~1.1}).

In Lemma~\ref{lem:crown-reduction}, coprime invariable generation forces the unique minimal normal subgroup $A$ of $L$ to be abelian.
Otherwise, the argument in~\cite{detomiCoprimeInvariableGeneration2015}*{proof of Theorem~1.2} would give a $2$-generated crown-based power.
The next lemma gives a more precise description of the crown-based power $A^t\rtimes H$, using the cohomological notation below.

Let a group $H$ act on an abelian group $(A,+)$.
Write $Z^1(H,A)$ for the group of $1$-cocycles under pointwise addition.
A $1$-cocycle is a map $\delta\colon H\to A$ satisfying $(hk)^\delta=(h^\delta)^k+k^\delta$ for all $h,k\in H$.
The subgroup of $1$-coboundaries in $Z^1(H,A)$ is
\begin{equation*}
    B^1(H,A)=\{\delta_a\mid a\in A\},
\end{equation*}
where $\delta_a\colon h\mapsto a-a^h$ (see~\cite{huppertFiniteGroups2025}*{Chapter~I, Definition~16.12}).
The first cohomology group $H^1(H,A)$ is the quotient $Z^1(H,A)/B^1(H,A)$ (see~\cite{huppertFiniteGroups2025}*{Chapter~I, Theorem~16.13}).

\begin{lemma}\label{lem:b-affine-quotient}
    Let $M$ be a finite group.
    Assume that $M$ is coprimely invariably generated and $d(M)=3$.
    Then there exist a normal subgroup $N$ of $M$ and an integer $t\geq 2$ such that the following hold:
    \begin{enumerate}
        \item $M/N\cong A^t\rtimes H$, where $H$ is a finite group acting faithfully and irreducibly on an $\mathbb F_p$-vector space $A$ for some prime $p$, and its action on $A^t$ is diagonal.
        \item $t=\dim_F A-\dim_F H^1(H,A)+1$ and $H^1(H,A)\neq 0$, where $F=\operatorname{End}_H(A)$.
        \item $R(H)=1$ and $p$ divides $|H|$.
    \end{enumerate}
\end{lemma}

\begin{proof}
    Choose a quotient $X$ of $M$ of least order with $d(X)>2$.
    Then $X$ is coprimely invariably generated, $d(X)=3$, and every proper quotient of $X$ is $2$-generated.
    By Lemma~\ref{lem:crown-reduction}, we may identify $X$ with $L_t$, where $L$ is monolithic primitive with socle $A$.
    If $A$ were non-abelian, the non-abelian case of~\cite{detomiCoprimeInvariableGeneration2015}*{proof of Theorem~1.2} would give $d(X)=2$, a contradiction.
    Thus $A$ is abelian and, by Lemma~\ref{lem:crown-reduction}, we have $L=A\rtimes H$ and $X\cong A^t\rtimes H$, where $H$ acts faithfully and irreducibly on the $\mathbb F_p$-vector space $A$ and $d(H)\leq2$.
    If $H=1$, then $X$ is an elementary abelian $p$-group and coprime invariable generation forces it to be cyclic, a contradiction.
    Hence $H\ne1$, and $F=\operatorname{End}_H(A)$ is a finite field by Schur's lemma and Wedderburn's theorem.

    Since $L$ is non-cyclic and $d(H)\leq2$, we have $d(L)=2$ by~\cite{lucchiniGeneratorsFiniteGroups1997a}*{Theorem~1.1}, so $t\geq2$.
    Write $n=\dim_F A$ and $s=\dim_F H^1(H,A)$.
    Applying the generation formula in~\cite{detomiCoprimeInvariableGeneration2015}*{Theorem~2.1} to $d(L_{t-1})\leq2<d(L_t)=3$ gives
    \begin{equation*}
        t-1+s\leq n<t+s.
    \end{equation*}
    Hence $t=n-s+1$.
    Since $L_t$ is coprimely invariably generated, \cite{detomiCoprimeInvariableGeneration2015}*{Theorem~4.1} gives $t\leq n$, so $s>0$.

    Since $s>0$, it follows from~\cite{guralnickPresentationsFiniteSimple2007}*{Lemma~5.2(1)} that $O_p(H)=O_{p'}(H)=1$, where $O_{p'}(H)$ is the largest normal subgroup of $H$ of order coprime to $p$.
    If $R(H)\ne 1$, then it contains an elementary abelian minimal normal subgroup of $H$, which must lie in $O_p(H)$ or $O_{p'}(H)$, a contradiction.
    Since $H\ne 1$ and $O_{p'}(H)=1$, we also have $p\mid |H|$.
    Take $N$ to be the kernel of the natural epimorphism $M\to X$.
\end{proof}

The next lemma gives a lower bound on the dimension of the space of values taken by $1$-cocycles at a fixed nonidentity element of $H$.

\begin{lemma}\label{lem:b-evaluation}
    Let $H$ be a finite group acting faithfully and irreducibly on an $\mathbb F_p$-vector space $A$ for some prime $p$.
    Assume that $H^1(H,A)\neq 0$ and write $F=\operatorname{End}_H(A)$.
    Then for every $1\ne h\in H$, the set
    \begin{equation*}
        U_h=\{h^\delta\mid\delta\in Z^1(H,A)\}
    \end{equation*}
    is an $F$-subspace of $A$ with $\dim_F U_h\geq\dim_F H^1(H,A)$.
\end{lemma}

\begin{proof}
    Since $H^1(H,A)\ne 0$, it follows from~\cite{guralnickPresentationsFiniteSimple2007}*{Lemma~5.2(2) and (3)} that the generalized Fitting subgroup $D=F^*(H)$ is a direct product $S_1\times\cdots\times S_r$ of non-abelian simple groups and that $H$ has a unique minimal normal subgroup.
    The product of the factors in each $H$-orbit is a minimal normal subgroup of $H$.
    Hence $D$ is the unique minimal normal subgroup of $H$, and $H$ permutes the factors transitively.
    By~\cite{guralnickPresentationsFiniteSimple2007}*{Lemma~5.2(4)}, at most one of the $S_i$ acts non-trivially on any irreducible $D$-invariant subspace of $A$.
    By Clifford's theorem~\cite{robinsonCourseTheoryGroups1996}*{8.1.3}, $A$ is a direct sum of irreducible $D$-invariant subspaces.
    Since $C_A(D)=0$ by faithful irreducibility, exactly one factor $S_i$ acts non-trivially on each such subspace.
    For $1\leq i\leq r$, let $A_i=[A,S_i]$ be the subspace spanned by $\{a^g-a\mid a\in A,\ g\in S_i\}$.
    Then
    \begin{equation*}
        A=A_1\oplus\cdots\oplus A_r,
    \end{equation*}
    with $A_i\ne 0$ and $C_{A_i}(S_i)=0$, and $S_i$ acts trivially on $A_j$ whenever $j\ne i$.
    Each $A_i$ is an $F$-subspace, since the elements of $F$ commute with the action of $S_i$.
    As $A_i^h=[A,S_i^h]$ for all $h\in H$, the summands are permuted transitively by $H$ and have a common $F$-dimension $n_0$.

    Write $n=\dim_F A$ and $s=\dim_F H^1(H,A)$.
    Since $C_A(H)=0$, the space $B^1(H,A)$ has dimension $n$, so $\dim_F Z^1(H,A)=n+s$.
    For each $i$, restriction to $S_i$ takes $Z^1(H,A)$ into $Z^1(S_i,A_i)$: for $j\ne i$, the $A_j$-coordinate of a restricted cocycle is a homomorphism from the perfect group $S_i$ to an abelian group, and hence is zero.
    We claim that the kernel of restriction consists exactly of the $1$-coboundaries $\delta_a$ with $a\in\bigoplus_{j\ne i}A_j$.
    Suppose that $\delta\in Z^1(H,A)$ vanishes on $S_i$.
    For $x\in S_i$ and $g\in H$, the cocycle identity gives
    \begin{equation*}
        (x^g)^\delta=g^\delta-(g^\delta)^{x^g}.
    \end{equation*}
    Thus on each $S_j$ the restriction of $\delta$ is a coboundary given by a vector in $A_j$, which we may take to be zero for $j=i$.
    Let $a$ be the sum of these vectors, so that $\delta-\delta_a$ vanishes on $D$.
    If a cocycle $\eta$ vanishes on $D$, comparing its values at $dx$ and $x(x^{-1}dx)$ for $d\in D$ and $x\in H$ gives $x^\eta\in C_A(D)=0$.
    Hence $\delta=\delta_a$, and the converse follows because $S_i$ acts trivially on $A_j$ for $j\ne i$.
    The kernel therefore has dimension $n-n_0$.
    Since $S_i$ is generated by two elements (see~\cite{kantorInvariableGenerationChebotarev2011}*{Theorem~1.3}), a cocycle in $Z^1(S_i,A_i)$ is determined by its two values on a generating pair.
    Thus $n+s\leq(n-n_0)+2n_0$, and hence $s\leq n_0$.

    Let $1\ne h\in H$.
    Since evaluation at $h$ is $F$-linear, its image $U_h$ is an $F$-subspace of $A$.
    If $h$ moves some summand $A_i$, then $A_i\cap A_i^h=0$, so the map $a\mapsto a-a^h$ embeds $A_i$ into $U_h$ and $\dim_F U_h\geq n_0\geq s$.

    Suppose that $h$ stabilizes every summand, so $h$ normalizes each $S_i$.
    Since $D$ is the unique minimal normal subgroup of $H$ and $C_H(D)\cap D=1$, we have $C_H(D)=1$.
    Choose $i$ such that $h$ does not centralize $S_i$, and set $J=\langle S_i,h\rangle$ and $C=C_J(S_i)$.
    Since $J/S_i$ is cyclic and $S_i$ is perfect, we have $J'=S_i$.
    Thus $[C,J]\leq C\cap J'=1$, so $C$ is central in $J$.
    If $gC$ centralizes the image of $S_i$ in $J/C$, then $[S_i,g]\leq S_i\cap C=1$, so $g\in C$.
    Thus the image of $S_i$ in $J/C$ has trivial centralizer.
    Every non-trivial normal subgroup of $J/C$ contains the image of $S_i$, since a normal subgroup intersecting it trivially would centralize it.
    Therefore every proper quotient of $J/C$ is cyclic.
    As $hC\ne 1$, \cite{burnessSpreadFiniteGroup2021}*{Theorem~1} gives $y\in J$ such that $J=\langle h,y\rangle C$.
    Since $C$ is central, $\langle h,y\rangle'=J'=S_i$, so $\langle h,y\rangle=J$.
    As $J/S_i$ is generated by $hS_i$, we may multiply $y$ by a suitable power of $h$ to arrange that $y\in S_i$ without changing $\langle h,y\rangle$.

    On the kernel of evaluation at $h$, evaluation at $y$ takes values in $A_i$.
    A cocycle that vanishes at both $h$ and $y$ vanishes on $J$ and hence on $S_i$.
    By the dimension of the restriction kernel computed above, the kernel of evaluation at $h$ has dimension at most $n_0+(n-n_0)=n$.
    Since $\dim_F Z^1(H,A)=n+s$, we obtain $\dim_F U_h\geq s$.
\end{proof}

We use Lemmas~\ref{lem:b-affine-quotient} and~\ref{lem:b-evaluation} to obtain the following restriction on element orders in a minimal exponent group $M$ with $d(M)=3$.

\begin{proposition}\label{prop:critical-sylow}
    Let $M$ be a minimal exponent group with $d(M)=3$.
    Then there exist a prime $p$ and an integer $a\geq 2$ such that $M$ has a $p$-subgroup $U$ and a maximal subgroup $P$ of $U$ satisfying the following:
    \begin{enumerate}
        \item $\exp P=\exp_p M=p^a$ and $\Omega_{a-1}(P)=P$.
        \item Every element of $U\setminus P$ has order dividing $p^{a-1}$.
    \end{enumerate}
\end{proposition}

\begin{proof}
    For each prime $r\in\pi(M)$, choose an element of $M$ of order $\exp_r M$.
    Any conjugates of these elements generate a subgroup of exponent $\exp M$, which must equal $M$ because $M$ is a minimal exponent group; hence $M$ is coprimely invariably generated.
    Lemma~\ref{lem:b-affine-quotient} therefore provides an epimorphism $\varphi:M\to V\rtimes H$, where $V=A^t$ and $A,H,p,t,F$ satisfy the conditions stated there.
    Write $\exp_p M=p^a$, $n=\dim_F A$, and $s=\dim_F H^1(H,A)$.
    For $1\ne h\in H$, let $U_h$ be as in Lemma~\ref{lem:b-evaluation}, and set $U_1=0$.

    Let $x\in M$ be any element of order $p^a$, and write $x^\varphi=hv$ with $h\in H$ and $v=(v_1,\ldots,v_t)\in V$.
    Replacing the chosen $p$-element by $x$ still gives a coprime invariable generating tuple for $M$.
    We show that $v_1+U_h,\ldots,v_t+U_h$ are linearly independent over $F$ in $A/U_h$.
    Suppose otherwise; then there exist a nonzero $F$-linear combination $\lambda:V\to A$ of the coordinate projections and some $\delta\in Z^1(H,A)$ such that $v^\lambda=h^\delta$.
    Since $\lambda$ is an $H$-epimorphism, the map $\psi_0:V\rtimes H\to A\rtimes H$ defined by $(kw)^{\psi_0}=k(w^\lambda)$ for $k\in H$ and $w\in V$ is an epimorphism.
    Its image on $x^\varphi$ is $h(h^\delta)$, which belongs to the complement $H_\delta=\{k(k^\delta)\mid k\in H\}$ to $A$ in $A\rtimes H$ (see~\cite{huppertFiniteGroups2025}*{Chapter~I, Theorem~17.3}).
    Let $y$ be the image of any of the remaining generators under $\varphi\psi_0$.
    Since $o(y)$ is coprime to $p$, the subgroup $A$ is a normal Hall subgroup of $A\langle y\rangle$, with complement $\langle y\rangle$.
    The intersection $A\langle y\rangle\cap H_\delta$ is another complement, since $A\langle y\rangle=A(A\langle y\rangle\cap H_\delta)$.
    By the Schur--Zassenhaus theorem, $y$ is conjugate in $A\langle y\rangle$ to an element of $H_\delta$.
    Thus the image of each generator has a conjugate in $H_\delta$, contradicting the invariable generation of $A\rtimes H$.
    Thus $v_1+U_h,\ldots,v_t+U_h$ are linearly independent over $F$.
    If $h\ne 1$, then Lemma~\ref{lem:b-evaluation} gives
    \begin{equation*}
        t\leq\dim_F(A/U_h)=n-\dim_F U_h\leq n-s=t-1,
    \end{equation*}
    a contradiction.
    Hence $h=1$, so $x^\varphi=v\in V$.
    Since $U_1=0$ and $t\geq 2$, the independence of the coordinates of $v$ implies that $v$ belongs to no single coordinate summand of $V$.

    Set $B=\{m\in M\mid m^\varphi\in V\}$ and choose $P\in\operatorname{Syl}_p(B)$.
    Every element of $M$ of order $p^a$ belongs to $B$, so $\exp P=\exp_p B=p^a$.
    For each $1\leq i\leq t$, let $P_i\leq P$ be the inverse image in $P$ of the $i$th coordinate summand of $V=A^t$.
    No $P_i$ contains an element of order $p^a$, so $\exp P_i\mid p^{a-1}$.
    Since $B^\varphi=V$ is a $p$-group, we have $P^\varphi=V$.
    As each $P_i$ contains $P\cap\ker\varphi$ and $P_1^\varphi,\ldots,P_t^\varphi$ generate $V$, we obtain $P=\langle P_1,\ldots,P_t\rangle$.
    Thus $P$ is generated by elements of order dividing $p^{a-1}$.
    Finally, the Frattini argument gives $M=BN_M(P)$, so $N_M(P)/N_B(P)\cong M/B\cong H$.
    Since $p\mid |H|$, we may choose a $p$-element $e\in N_M(P)$ such that $eB$ has order $p$ in $M/B$.
    As $e\notin B$, we have $p\leq o(e)\leq p^{a-1}$, so $a\geq 2$.
    Set $U=P\langle e\rangle$, a $p$-subgroup of $M$ since $e$ normalizes $P$.
    Since $P$ is a Sylow $p$-subgroup of $B$, we have $U\cap B=P$.
    Thus $[U:P]=|UB/B|=p$, and every element of $U\setminus P$ lies outside $B$ and therefore has order dividing $p^{a-1}$.
\end{proof}

\section{Exponents of counterexamples}
\label{sec:proof-theorem-b}

We first use Proposition~\ref{prop:critical-sylow} to obtain a divisibility condition on the exponent of a counterexample.
This condition will be used to establish the lower bound in Theorem~\ref{thm:minimum-exponent}, after which we determine when equality holds.

\begin{proposition}\label{prop:b-exponent-divisibility}
    Let $G$ be a finite group with $G\notin \mathcal T$.
    Then $p^2(p,6)\mid\exp G$ for some prime $p$.
\end{proposition}

\begin{proof}
    Choose a subgroup $M\leq G$ of least order with $\exp M=\exp G$.
    Then $M$ is a minimal exponent group; since $G\notin\mathcal T$, we have $d(M)\geq 3$, and~\cite{detomiProbabilisticGenerationFinite2013a}*{Theorem~1.6} gives $d(M)=3$.
    Let $p,a,U,P$ be as in Proposition~\ref{prop:critical-sylow}.
    Because $a\geq 2$ and $p^a\mid\exp G$, the desired divisibility holds immediately when $p\geq 5$ or $a\geq 3$.
    Assume for a contradiction that $p\in\{2,3\}$ and $a=2$, and choose $e\in U\setminus P$.
    Then $e$ normalizes $P$, and $e^p=1$ and $(xe)^p=1$ for all $x\in P$.

    If $p=2$, then $(xe)^2=1$ and $e^2=1$ imply $x^e=x^{-1}$ for every $x\in P$, so $P$ is abelian.
    Since $P$ is generated by elements of order dividing $2$, we obtain $\exp P\mid 2$, contradicting $\exp P=4$.

    Suppose that $p=3$, and define $\alpha\in\operatorname{Aut}(P)$ by $x^\alpha=x^{e^{-1}}$ for $x\in P$.
    Since $e^3=1$, for every $x\in P$ we have $(xe)^3=xx^\alpha x^{\alpha^2}$, so
    \begin{equation*}
        \alpha^3=1,
        \qquad
        xx^\alpha x^{\alpha^2}=1.
    \end{equation*}
    By~\cite{nagySPLITTINGAUTOMORPHISMSMOUFANG2004}*{Theorem~3.2}, $P$ is a $2$-Engel group, meaning that $[[u,v],v]=1$ for all $u,v\in P$.
    Interchanging $u$ and $v$ gives $[[v,u],u]=1$; since $[v,u]=[u,v]^{-1}$, the commutator $[u,v]$ centralizes both $u$ and $v$.
    Consequently, for any $u,v\in P$ with $u^3=v^3=1$, we have $[v,u]^3=[v^3,u]=1$ and $(uv)^3=u^3v^3[v,u]^3=1$.
    Thus the elements of $P$ of order dividing $3$ form a subgroup, which must equal $P$ since these elements generate $P$.
    This contradicts $\exp P=9$.
\end{proof}

To analyse equality in Theorem~\ref{thm:minimum-exponent}, we need two facts about elements of maximal $2$-power order.

\begin{lemma}\label{lem:b-maximal-two-elements}
    Let $G$ be a finite group with $G\notin \mathcal T$.
    Suppose that $N\unlhd G$ and $\exp G=2^a\cdot 3\cdot 5$ for some positive integer $a$.
    If $G/N$ is almost simple with socle isomorphic to $A_5$ or $A_6$, then every element of $G$ of order $2^a$ lies in $N$.
\end{lemma}

\begin{proof}
    Set $K=G/N$ and let $S$ be the socle of $K$.
    Since $S$ is non-abelian simple and its Sylow $5$-subgroups are not normal in $S$, the conjugation action of $S$ on $\operatorname{Syl}_5(S)$ is non-trivial and hence faithful.
    The kernel of the conjugation action of $K$ on $\operatorname{Syl}_5(S)$ intersects $S$ trivially and therefore centralizes $S$; as $K$ is almost simple with socle $S$, this kernel is trivial.
    Given $1\ne k\in K$, choose $U=\langle u\rangle\in\operatorname{Syl}_5(S)$ such that $U^k\ne U$, and set $J=\langle k,u\rangle$.
    Then $J\cap S$ contains the distinct Sylow $5$-subgroups $U$ and $U^k$.
    If $3\nmid |J|$, then $|J\cap S|$ divides $40$, so the number of Sylow $5$-subgroups of $J\cap S$ divides $8$ and is congruent to $1$ modulo $5$.
    Hence $J\cap S$ has a unique Sylow $5$-subgroup, a contradiction.
    Therefore $3\mid |J|$, so $15\mid |J|$.

    Suppose now that $x\in G\setminus N$ satisfies $o(x)=2^a$.
    Applying the preceding paragraph to $k=xN\ne 1$ and choosing a preimage $y\in G$ of $u$, we see that $\langle x,y\rangle N/N=J$ has order divisible by $15$ and hence contains elements of orders $3$ and $5$.
    Thus $15\mid\exp\langle x,y\rangle$, and since $o(x)=2^a$, we obtain $\exp\langle x,y\rangle=\exp G$, contradicting $G\notin\mathcal T$.
\end{proof}

\begin{lemma}\label{lem:b-order-five-automorphism}
    Let $P$ be a finite $2$-group and $x$ an element of maximal order in $P$.
    If $P$ admits an automorphism of odd order at least $5$, then there is an involution in $P\setminus\langle x\rangle$ that centralizes $x$.
\end{lemma}

\begin{proof}
    Let $a$ be an automorphism of $P$ of odd order at least $5$.
    By~\cite{bensonGroupCohomologyControl2014}*{Theorem~2.1}, $P$ has a characteristic subgroup $D$ of exponent dividing $4$ on which $\langle a\rangle$ acts faithfully.
    Put $D_0=D$ and $D_{j+1}=[D_j,P]$ for $j\geq 0$.
    Since this series terminates at $1$ and $b=a^3$ acts non-trivially on $D$, we may choose $j$ maximal such that $b$ acts non-trivially on $D_j$.
    Then $b$ fixes $D_{j+1}$ pointwise, so by coprime action it cannot act trivially on $D_j/D_{j+1}$.
    If $|D_j:D_{j+1}|\leq 4$, then the automorphism induced by $a$ on $D_j/D_{j+1}$ has order dividing $3$, so $b=a^3$ acts trivially on this quotient, a contradiction.
    Hence $|D_j:D_{j+1}|>4$.

    The $D_j$-conjugacy class of $x$ lies in $xD_{j+1}$, so
    \begin{equation*}
        |C_{D_j}(x)|\geq |D_j:D_{j+1}|>4.
    \end{equation*}
    Set $X=\langle x\rangle$.
    Since $\exp D$ divides $4$ and $X$ is cyclic, we have $|D\cap X|\leq 4$, so $C_P(x)/X$ is non-trivial.
    Choose $y\in C_P(x)$ such that $yX$ is an involution, and write $y^2=x^i$.
    Write $e=o(x)=\exp P$.
    Since $1=y^e=x^{ie/2}$, it follows that $i$ is even.
    Then $yx^{-i/2}$ is an involution outside $X$ centralizing $x$.
\end{proof}

\begin{proof}[Proof of Theorem~\ref{thm:minimum-exponent}]
    Let $G\notin\mathcal T$ be a finite group.
    If $|\pi(G)|\leq 2$, then choosing one element of order $\exp_p G$ for each $p\in\pi(G)$ would give a $2$-generated subgroup of exponent $\exp G$, a contradiction.
    Hence $|\pi(G)|\geq 3$.
    Proposition~\ref{prop:b-exponent-divisibility} gives a prime $p$ with $p^2(p,6)\mid\exp G$.
    Depending on whether $p=2$, $p=3$ or $p\geq 5$, the presence of at least two other prime divisors of $\exp G$ yields
    \begin{equation*}
        \exp G\geq 8\cdot 3\cdot 5=120,\qquad
        \exp G\geq 27\cdot 2\cdot 5=270,\qquad
        \exp G\geq 6p^2\geq 150,
    \end{equation*}
    so $\exp G\geq 120$.

    Assume first that $\exp G=120$.
    If $G$ contained an element of order $15$, $24$ or $40$, pairing it with an element of order $8$, $5$ or $3$, respectively, would produce a $2$-generated subgroup of exponent $120$; thus $G$ has no element of order $15$, $24$ or $40$.
    By~\cite{lucchiniBoundedlyGeneratedSubgroups2012}*{Theorem~E}, every finite solvable group belongs to $\mathcal T$, so $K=G/R(G)$ is non-trivial.
    Moreover, $K$ has no element of order $15$, as any preimage in $G$ of such an element would have order divisible by $15$ and hence an appropriate power of order $15$.

    Let $S$ be a non-abelian simple direct factor of the socle of $K$.
    Then $\pi(S)\subseteq\{2,3,5\}$, and Burnside's $p^aq^b$-theorem (see~\cite{kurzweilTheoryFiniteGroups2004}*{Section~10.2, Theorem~10.2.1}) implies $\pi(S)=\{2,3,5\}$.
    Since $\pi(S)=\{2,3,5\}$, it follows from the list in~\cite{ashrafi78decomposableFinite2005}*{Theorem~1.3} that $S$ is isomorphic to $A_5$, $A_6$ or $\operatorname{PSU}_4(2)$.
    Since $\operatorname{PSU}_4(2)$ contains elements of order $9$ (see~\cite{conwayAtlasFiniteGroups1985}*{p.~27}) whereas $\exp K\mid 120$, we have $S\cong A_5$ or $S\cong A_6$.
    Because $R(K)=1$, the socle of $K$ is a direct product of copies of $A_5$ and $A_6$; if there were at least two factors, elements of orders $3$ and $5$ in distinct factors would commute and have product of order $15$ in $K$, which is impossible.
    Hence the socle of $K$ is a single simple group $S$ isomorphic to $A_5$ or $A_6$.
    As $C_K(S)\cap S=Z(S)=1$ and $R(K)=1$, the normal subgroup $C_K(S)$ contains no minimal normal subgroup of $K$ and is therefore trivial, so $K$ embeds in $\operatorname{Aut}(S)$ as an almost simple group with socle $S$.

    Applying Lemma~\ref{lem:b-maximal-two-elements} with $N=R(G)$ shows that every element of $G$ of order $8$ belongs to $R(G)$.
    If $3$ or $5$ divided $|R(G)|$, adjoining an element of $G$ of the remaining odd prime order $5$ or $3$ to $R(G)$ would yield a solvable subgroup of $G$ of exponent $120$, contradicting~\cite{lucchiniBoundedlyGeneratedSubgroups2012}*{Theorem~E}.
    Thus $P=R(G)=O_2(G)$ and $\exp P=8$.

    Let $W=P/\Phi(P)$, written additively and endowed with the right conjugation action of $K=G/P$.
    Suppose that $h\in K$ has order $4$, and choose a preimage $\hat h\in G$ of $h$.
    The inverse image of $\langle h\rangle$ is a $2$-group since $P$ is a $2$-group.
    For every $u\in P$, both $\hat h$ and $u\hat h$ are $2$-elements outside $P$, so neither has order $8$; since their images in $K$ have order $4$, we obtain $\hat h^4=(u\hat h)^4=1$.
    Passing to $G/\Phi(P)$ and writing $w=u\Phi(P)\in W$, the expansion $(u\hat h)^4=uu^{\hat h^{-1}}u^{\hat h^{-2}}u^{\hat h^{-3}}\hat h^4$ gives
    \begin{equation}\label{eq:b-fourth-power-norm}
        w+w^h+w^{h^2}+w^{h^3}=0
    \end{equation}
    for all $w\in W$.
    Suppose further that $h$ normalizes an abelian subgroup $D\leq K$ of odd order and that $h^2$ inverts $D$.
    Extending scalars to an algebraic closure of $\mathbb F_2$, we decompose $W$ into weight spaces for the coprime action of $D$, which are permuted by $h$.
    Because $|D|$ is odd, no non-trivial linear character of $D$ equals its inverse, so every non-trivial character of $D$ lies in an $h$-orbit of length $4$.
    If the weight space of some non-trivial character were nonzero, evaluating the left-hand side of~\eqref{eq:b-fourth-power-norm} at a nonzero vector in that weight space would produce a sum of four nonzero vectors in distinct weight spaces, a contradiction.
    Hence $D$ acts trivially on $W$.

    If $S=A_6$, take $D=\langle(1\,2\,3),(4\,5\,6)\rangle$ and $h=(1\,4\,2\,5)(3\,6)$ in $S$.
    If $S=A_5$ and $K>S$, then $K\cong S_5$ because $\operatorname{Aut}(A_5)\cong S_5$ (see~\cite{conwayAtlasFiniteGroups1985}*{p.~2}); viewing $S_5$ as acting on $\mathbb F_5$, take $D$ to be the translation subgroup of order $5$ and $h$ to be multiplication by $2$.
    In either case, $h$ has order $4$, normalizes $D$ and satisfies $d^{h^2}=d^{-1}$ for all $d\in D$, so $D$ acts trivially on $W$.
    Choose an element of $D$ of odd prime order $r\in\{3,5\}$.
    Since $P$ is a $2$-group, the Schur--Zassenhaus theorem gives a preimage $z\in G$ of order $r$.
    Since $z$ has odd order and induces the identity on $W=P/\Phi(P)$, it follows from~\cite{huppertFiniteGroups2025}*{Chapter~III, Theorem~3.18} that $z$ centralizes $P$.
    Multiplying $z$ by an element of $P$ of order $8$ then produces an element of $G$ of order $8r\in\{24,40\}$, a contradiction.
    Thus $G/O_2(G)=K\cong A_5$, and $\exp O_2(G)=8$ implies that $O_2(G)$ contains no subgroup isomorphic to $C_{16}\times C_2$.

    Conversely, suppose that $P=O_2(G)$ contains no subgroup isomorphic to $C_{16}\times C_2$ and that $G/P\cong A_5$.
    Since $P$ is a $2$-group, the odd part of $\exp G$ equals the odd part of $\exp(G/P)$, which is $15$.
    By Lemma~\ref{lem:b-maximal-two-elements}, every element of $G$ of order $\exp_2 G$ belongs to $P$, so $\exp G=15e$, where $e=\exp P$.
    The lower bound $\exp G\geq 120$ gives $e\geq 8$.
    Choose elements $x\in P$ of order $e$ and $h,k\in G$ of orders $5$ and $3$, respectively.
    If $h$ centralized $x$, then $o(xh)=5e$ and $\langle xh,k\rangle$ would have exponent $15e=\exp G$, contrary to $G\notin\mathcal T$.
    Hence $h$ induces an automorphism of order $5$ on $P$.
    By Lemma~\ref{lem:b-order-five-automorphism}, there is an involution $b\in P\setminus\langle x\rangle$ centralizing $x$, so $\langle x,b\rangle\cong C_e\times C_2$.
    If $e>8$, then $16\mid e$ and this subgroup contains a copy of $C_{16}\times C_2$, a contradiction.
    Therefore $e=8$ and $\exp G=120$.
\end{proof}

\section{Nilpotency classes of Sylow subgroups}
\label{sec:proof-theorem-c}

We prove Theorem~\ref{thm:sylow-class} by studying powers in $p$-groups of nilpotency class at most $p$.
The following lemma shows that if every element of a coset $Pe$ has order dividing $p^k$, then the map $x\mapsto x^{p^k}$ is a homomorphism on $P$.

\begin{lemma}\label{lem:c-coset-powers}
    Let $G$ be a finite $p$-group of nilpotency class at most $p$, where $p$ is a prime.
    Let $P\leq G$ and $e\in G$, and let $k$ be a positive integer.
    Suppose $(xe)^{p^k}=1$ for all $x\in P$.
    Then $(xy)^{p^k}=x^{p^k}y^{p^k}$ for all $x,y\in P$.
\end{lemma}

\begin{proof}
    Put $m=p^k$ and $U=\langle P,e\rangle$.
    Then $U$ has nilpotency class at most $p$ and is generated by $Pe$.
    The quotient $U/\gamma_p(U)$ has class less than $p$ and is therefore regular by~\cite{huppertFiniteGroups2025}*{Chapter~III, Theorem~10.2(a)}.
    Its elements of order dividing $m$ form a subgroup by~\cite{huppertFiniteGroups2025}*{Chapter~III, Main Theorem~10.5(a)}, and they generate the quotient.
    Thus every $m$th power in $U$ lies in $\gamma_p(U)\leq Z(U)$, so $\exp(U/Z(U))\mid m$.
    Since $U$ has nilpotency class at most $p$, \cite{antonyPropertyPgroupsNilpotency2022}*{Theorem~2.4} gives $\exp U'\mid\exp(U/Z(U))\mid m$.

    In the collection formula for $(xy)^n$ (see~\cite{struikNilpotentProductsCyclic1960}*{Theorem~H2}), the exponent of each basic commutator of weight $w$ is an integer linear combination of $\binom{n}{1},\ldots,\binom{n}{w}$.
    The coefficients are independent of $n$ and of the elements substituted for $x$ and $y$.
    The weight of a commutator counts the occurrences of the input letters.
    In $U$, commutators of weight $p$ are central and multiplicative in each entry.

    For $1\leq j<p$, we have $m\mid\binom{m}{j}$, since $j\binom{m}{j}=m\binom{m-1}{j-1}$ and $p\nmid j$.
    Thus every correction factor of weight less than $p$ in the collection of $(xy)^m$ is trivial.
    The remaining correction factors are powers of central commutators of weight $p$ with exponents divisible by $m/p$, since $\binom{m}{p}=(m/p)\binom{m-1}{p-1}$.
    As $\exp U'\mid m$, these factors lie in the central elementary abelian subgroup $C=\Omega_1(\gamma_p(U))$, which we write additively.
    For $x\in P$, we have $(xe)^m=e^m=1$, so $x^m$ also lies in $C$.
    Write $x^\theta=x^m$ for $x\in P$, viewed as an element of $C$.

    Fix $x\in P$, and for $1\leq r<p$ let $D_r(x,e)$ be the sum in $C$ of the correction factors in the collection of $(xe)^m$ whose underlying commutators contain $r$ occurrences of $x$.
    For each $\lambda\in\{0,\ldots,p-1\}$, the equality $(x^\lambda e)^m=1$ and the multilinearity of the weight-$p$ commutators give
    \begin{equation*}
        0=\lambda x^\theta+\sum_{r=1}^{p-1}\lambda^r D_r(x,e).
    \end{equation*}
    This polynomial over $\mathbb F_p$ with coefficients in $C$ has degree at most $p-1$ and vanishes at all $p$ scalars, so its linear coefficient is zero.
    Hence $x^\theta=-D_1(x,e)$.
    Each commutator contributing to $D_1(x,e)$ contains $x$ in only one entry, so $x\mapsto D_1(x,e)$ is a homomorphism from $P$ to $C$.
    Therefore $\theta$ is a homomorphism on $P$.
\end{proof}

\begin{proof}[Proof of Theorem~\ref{thm:sylow-class}]
    Suppose for a contradiction that $G\notin\mathcal T$, and choose a subgroup $M\leq G$ of least order with $\exp M=\exp G$.
    Then $M$ is a minimal exponent group with $d(M)\geq 3$, and~\cite{detomiProbabilisticGenerationFinite2013a}*{Theorem~1.6} gives $d(M)=3$.
    Take $p,a,U,P$ as in Proposition~\ref{prop:critical-sylow}, put $m=p^{a-1}$, and choose $e\in U\setminus P$.
    The $p$-subgroup $U$ of $G$ has class at most $p$ by hypothesis.
    Since $Pe\subseteq U\setminus P$, every element of $Pe$ has order dividing $m$ by Proposition~\ref{prop:critical-sylow}.
    By Lemma~\ref{lem:c-coset-powers}, the map $x\mapsto x^m$ is a homomorphism on $P$.
    Since its kernel contains every element of order dividing $m$ and $\Omega_{a-1}(P)=P$, the kernel is $P$.
    Hence $\exp P\mid m$, contradicting $\exp P=pm$.
\end{proof}

\section{The solvable residual and its radical}
\label{sec:proof-theorem-d}

We use the crown-based power reduction of Lemma~\ref{lem:crown-reduction} again to prove Theorem~\ref{thm:radical-commutator}.
The following lemma gives conditions under which a quotient of least order that is not $2$-generated has trivial solvable radical.
This excludes the abelian case of the crown-based power reduction.

\begin{lemma}\label{lem:d-abelian-layer}
    Let $H$ be a finite group and $A$ an abelian normal subgroup of $H$.
    Among the normal subgroups $V$ of $H$ with $d(H/V)>2$, choose $N$ of maximal order.
    Set $P=(H/A)^{(\infty)}$.
    Assume further that the following hold:
    \begin{enumerate}
        \item $P/Z(P)$ is a direct product of non-abelian simple groups, possibly trivial.
        \item $d(H/H^{(\infty)})\leq 2$.
        \item For every proper subgroup $K$ of $H$, either $KA<H$ or $\exp K<\exp H$.
    \end{enumerate}
    Then $R(H/N)=1$.
\end{lemma}

\begin{proof}
    Choose a subgroup $L\leq H$ of least order satisfying $LA=H$, and set $F=L\cap A$.
    If $M$ were a maximal subgroup of $L$ not containing $F$, then $MF=L$ and hence $MA=MFA=LA=H$, contradicting the minimality of $L$; thus $F\leq\Phi(L)$.

    For each prime $p\in\pi(H)$ with $\exp_p H>\exp_p L$, write $m=\exp_p L$ and $\exp_p H=mp^k$ with $k\geq 1$.
    Choose Sylow $p$-subgroups $A_p$ of $A$ and $L_p$ of $L$, so that $A_pL_p$ is a Sylow $p$-subgroup of $H$.
    Then there exist $a\in A_p$ and $v\in L_p$ with $o(av)=mp^k$.
    Since $A_p$ is abelian, the map $\nu:A_p\to A_p$ defined by
    \begin{equation*}
        b^\nu=\prod_{i=0}^{m-1}b^{v^{-i}}
    \end{equation*}
    for $b\in A_p$ is an endomorphism of $A_p$.
    Because $v^m=1$, we have $(bv)^m=b^\nu$ for every $b\in A_p$.
    Each $bv$ belongs to the $p$-group $A_pL_p$ of exponent $mp^k$, so $(bv)^m$ has order dividing $p^k$, with equality for $b=a$; hence $\exp(A_p^\nu)=p^k$.
    Choose an $L$-invariant subgroup $B_p\leq A_p$ of least order with $\exp(B_p^\nu)=p^k$.
    If $M_1$ and $M_2$ were distinct maximal $L$-invariant subgroups of $B_p$, then $B_p=M_1M_2$, while minimality of $B_p$ would give $\exp(M_1^\nu)\mid p^{k-1}$ and $\exp(M_2^\nu)\mid p^{k-1}$, contradicting $\exp(B_p^\nu)=\exp(M_1^\nu M_2^\nu)=p^k$.
    Thus $B_p$ has a unique maximal $L$-invariant subgroup, and consequently every non-trivial completely reducible quotient of $B_p$ as an $L$-group is irreducible.

    For all primes $p\in\pi(H)$ with $\exp_p H=\exp_p L$, set $B_p=1$, and put $B=\prod_{p\in\pi(H)}B_p\unlhd H$.
    At each prime $p$ with $\exp_p H>\exp_p L$, our choice of $B_p$ supplies $b\in B_p$ such that $o((bv)^m)=p^k$ and hence $o(bv)=\exp_p H$, whereas at the remaining primes $L$ already contains elements of order $\exp_p H$.
    Therefore $\exp(BL)=\exp H$.
    Since $(BL)A=LA=H$, the hypothesis on $H$ forces $BL=H$, which implies $A=B(L\cap A)=BF$.

    Set $C=H/N$, and let $f\colon H\to C$ be the natural epimorphism.
    By Lemma~\ref{lem:crown-reduction}, we have $C\cong (L_0)_t$ for some monolithic primitive group $L_0$ with socle $V$.
    If $V$ is non-abelian, then $R(C)\cap V^t=1$ since $V^t$ is a direct product of non-abelian simple groups.
    In this case, $R(C)\leq C_C(V^t)=1$ by Lemma~\ref{lem:crown-reduction}, as required.
    It remains to show that $V$ cannot be abelian.
    Assume that $V$ is abelian, of prime exponent $p$.
    Since $d(H/H^{(\infty)})\leq 2$ and $d(C)>2$, the group $C$ is non-solvable.
    By Lemma~\ref{lem:crown-reduction}, we may write $C=W\rtimes T$, where $W=V^t$ and $V$ is a faithful irreducible $\mathbb F_p T$-module.
    For any non-trivial $T$-invariant subgroup $U\leq W$, at least one coordinate projection $W\to V$ maps $U$ onto $V$, which implies $C_T(U)=1$ and hence $C_C(U)=W$.
    If $A^f\cap W=1$, then $[A^f,W]=1$ and $A^f\leq C_C(W)=W$; if $A^f\cap W\ne 1$, then the abelian group $A^f$ centralizes the non-trivial $T$-invariant subgroup $A^f\cap W$, giving again $A^f\leq C_C(A^f\cap W)=W$.
    Thus $A^f\leq W$.

    Set $J=L^f$ and $U=J\cap W$.
    From $LA=H$ and $A^f\leq W$, we see that $JW=C$, so $J$ projects onto $T$ and $U$ is a $T$-invariant subgroup of $W$.
    Since $W=V^t$ is completely reducible as an $\mathbb F_p T$-module, $U$ admits a $T$-invariant complement $W_0$ in $W$.
    Then $J=U\rtimes J_0$, where $J_0=J\cap(W_0\rtimes T)$ maps isomorphically onto $T$.
    Let $1\ne u\in U$ and choose a coordinate projection $W\to V$ with nonzero value at $u$.
    Its restriction to $U$ maps onto $V$ by irreducibility, so its kernel $U_0$ is a maximal $T$-invariant subgroup of $U$ not containing $u$.
    Thus $U_0\rtimes J_0$ is a maximal subgroup of $J$ not containing $u$, and hence $\Phi(J)\cap U=1$.
    Since $F\leq\Phi(L)\cap A$ and $A^f\leq W$, we obtain $F^f\leq\Phi(J)\cap U=1$.

    Consequently, $f\vert_L$ factors through $L/F\cong H/A$, so $J$ is a quotient of $H/A$ and $J^{(\infty)}$ is a quotient of $P=(H/A)^{(\infty)}$.
    Because $P/Z(P)$ is a direct product of non-abelian simple groups, $J^{(\infty)}/Z(J^{(\infty)})$ is also a direct product of non-abelian simple groups, and therefore every abelian normal subgroup of $J^{(\infty)}$ lies in $Z(J^{(\infty)})$.
    In particular, $[U,J^{(\infty)}]\leq U\cap J^{(\infty)}\leq Z(J^{(\infty)})$.
    For each $u\in U$, the commutator identities show that $j\mapsto[u,j]$ is a homomorphism from the perfect group $J^{(\infty)}$ into the abelian group $Z(J^{(\infty)})$ and is therefore trivial.
    Hence $[U,J^{(\infty)}]=1$.
    If $U\ne 1$, this gives $J^{(\infty)}\leq C_C(U)=W$, which forces $J^{(\infty)}=(J^{(\infty)})'=1$ and makes $C=A^fJ$ solvable, a contradiction.
    Thus $U=1$.

    From $JW=C$, $A^f\leq W$, $H=LA$ and $J\cap W=U=1$, we deduce that $W=A^f$.
    Since $A=BF$, $F^f=1$ and $W$ is an elementary abelian $p$-group, it follows that $W=B^f=B_p^f$.
    Because $J=L^f$ maps onto $T$, the group $W=V^t$ is a non-trivial completely reducible quotient of $B_p$ as an $L$-group.
    By our choice of $B_p$, this quotient must be irreducible, so $t=1$ and $C\cong L_0$.
    Since $C$ is non-solvable and hence non-cyclic, and $d(T)\leq 2$ by Lemma~\ref{lem:crown-reduction}, \cite{lucchiniGeneratorsFiniteGroups1997a}*{Theorem~1.1} yields $d(C)=\max\{2,d(T)\}=2$, contradicting $d(C)>2$.
\end{proof}

\begin{proof}[Proof of Theorem~\ref{thm:radical-commutator}]
    Let $D=G^{(\infty)}$, $R=R(D)$ and $A=[R,D]$.
    By hypothesis, $A$ is abelian and $D/R$ is a direct product of non-abelian simple groups.
    Since $G$ is non-solvable, $D$ is a non-trivial perfect group, so $D/R$ is non-trivial.
    Both $R$ and $A$ are characteristic in $D$ and hence normal in $G$, and $[R,D]=A$ means that $R/A\leq Z(D/A)$.

    Among all subgroups of $G$ containing $D$ and having exponent $\exp G$, choose $X$ of least order.
    Then every subgroup $K\leq X$ with $\exp K=\exp X$ satisfies $\exp(KD)=\exp X$ and hence $KD=X$.

    Next, choose a subgroup $Y\leq X$ of least order subject to containing $R$, satisfying $\exp Y=\exp X$, and having $B=(Y\cap D)/R$ equal to a non-trivial direct product of non-abelian simple groups; the group $X$ itself shows that such subgroups exist.
    Note that $\exp Y=\exp X$ gives $YD=X$.
    Set $T_0=(Y\cap D)/A$ and $P=T_0'$.
    Since $T_0/(R/A)\cong B$ is perfect and $R/A\leq Z(T_0)$, we have $T_0=P(R/A)$ and $P=P'$.
    Because $Z(B)=1$, it follows that $P\cap(R/A)=Z(P)$ and $P/Z(P)\cong B$.
    Moreover, $P$ is characteristic in $T_0\unlhd Y/A$ and hence normal in $Y/A$; since $T_0/P$ is abelian and $(Y/A)/T_0\cong Y/(Y\cap D)\cong X/D$ is solvable, $(Y/A)/P$ is solvable.

    Choose $H\leq Y$ of least order such that $\exp H=\exp Y$ and $E=HA/A$ contains $P$, and set $A_H=H\cap A$, so that $H/A_H\cong E$.
    Since $P$ is perfect and $E/P$ is solvable, we have $E^{(\infty)}=P$, and therefore $H^{(\infty)}$ maps onto $P$.
    For each prime $p\in\pi(H)$, choose $h_p\in H$ of order $\exp_p H$.
    Given any elements $g_p\in H$ for $p\in\pi(H)$, let $H_1$ be the subgroup of $H$ generated by $H^{(\infty)}$ together with $\{h_p^{g_p}\mid p\in\pi(H)\}$.
    Then $\exp H_1=\exp H$ and $H_1A/A\geq P$, so minimality of $H$ gives $H_1=H$.
    Thus the cosets $h_pH^{(\infty)}$ ($p\in\pi(H)$) have pairwise coprime orders and invariably generate the solvable quotient $H/H^{(\infty)}$, whence~\cite{detomiCoprimeInvariableGeneration2015}*{Theorem~1.3} yields $d(H/H^{(\infty)})\leq 2$.
    Furthermore, if $K\leq H$ satisfies $KA_H=H$ and $\exp K=\exp H$, then $KA/A=HA/A=E\geq P$, and minimality of $H$ forces $K=H$.

    Suppose for a contradiction that $d(H)>2$, and let $C$ be a quotient of $H$ of least order with $d(C)>2$.
    By Lemma~\ref{lem:d-abelian-layer}, we have $R(C)=1$.
    Thus in the crown-based power $C=L_t$ given by Lemma~\ref{lem:crown-reduction}, the socle $V$ of $L$ is non-abelian, since otherwise $V^t$ would be a non-trivial abelian normal subgroup of $C$.
    Write $V\cong S^n$ for a non-abelian simple group $S$, and note that $C_C(V^t)=1$ by Lemma~\ref{lem:crown-reduction}.
    Since $R(C)=1$, the image of $A_H$ in $C$ is trivial, so the quotient map $H\to C$ factors through an epimorphism $\psi:E\to C$.
    Under $\psi$, the solvable residual $P=E^{(\infty)}$ maps onto $C^{(\infty)}$, which contains the perfect normal subgroup $V^t$.

    Consider the natural homomorphism $\eta:E=HA/A\to Y/R$.
    Since $P\leq E$ maps onto $(Y\cap D)/R=B$, the image $E^\eta$ contains $B$; since $\exp H=\exp X$ implies $HD=X=YD$, the image $E^\eta$ also maps onto $Y/(Y\cap D)$, so $\eta$ is surjective.
    Its kernel $\ker\eta=E\cap(R/A)$ centralizes $P$, and therefore $(\ker\eta)^\psi$ centralizes $P^\psi=C^{(\infty)}\geq V^t$; by $C_C(V^t)=1$, we obtain $(\ker\eta)^\psi=1$.
    Thus $\psi$ factors through an epimorphism $\bar\psi:Y/R\to C$ sending $B$ onto $C^{(\infty)}$.
    Because $B$ is a direct product of non-abelian simple groups, its quotient $C^{(\infty)}$ is also a direct product of non-abelian simple groups, and the normal subgroup $V^t$ of $C^{(\infty)}$ admits a direct complement in $C^{(\infty)}$ centralizing $V^t$.
    Since $C_C(V^t)=1$, this complement is trivial, whence $C^{(\infty)}=V^t$.

    Put $b=|V|/(2n|\operatorname{Out}(S)|)$.
    As $d(C)>2$ and every proper quotient of $C$ is $2$-generated, \cite{detomiCoprimeInvariableGeneration2015}*{Lemma~5.4} implies $t>b$.
    For each prime $p\in\pi(Y)$, choose $y_p\in Y$ of order $\exp_p Y$ and write $(y_pR)^{\bar\psi}=(\ell_{p,1},\ldots,\ell_{p,t})\in L_t$.
    For fixed $p$, all coordinates $\ell_{p,1},\ldots,\ell_{p,t}$ are $p$-elements lying in a single coset of $V$ in $L$.
    For each coordinate index $1\leq i\leq t$, record the tuple of $V$-conjugacy classes of $\ell_{p,i}$ across all $p\in\pi(Y)$.
    Applying~\cite{detomiCoprimeInvariableGeneration2015}*{Lemma~5.3} to the pairwise disjoint sets $\{p\}$ for $p\in\pi(Y)$, we obtain at most $b$ distinct tuples of $V$-conjugacy classes.
    Because $t>b$, there exist indices $1\leq i<j\leq t$ with the same tuple of $V$-conjugacy classes; in particular, $t\geq 2$.

    For each $p\in\pi(Y)$, choose an element of $V$ that conjugates $\ell_{p,j}$ to $\ell_{p,i}$.
    Since $(Y\cap D)/R=B$ maps onto $V^t$ under $\bar\psi$, we may lift the element of $V^t$ with this entry in coordinate $j$ and identity entries elsewhere to $Y\cap D$.
    Conjugating $y_p$ by this lift gives an element $\tilde y_p$ whose image in $L_t$ has equal $i$th and $j$th coordinates.
    Let $C_0=\{(\ell_1,\ldots,\ell_t)\in L_t\mid \ell_i=\ell_j\}<C$, and let $Y_0<Y$ be the full inverse image of $C_0$ in $Y$ under $Y\to Y/R\xrightarrow{\bar\psi}C$.
    Then $R\leq Y_0$, and $\tilde y_p\in Y_0$ for all $p\in\pi(Y)$, so $\exp Y_0=\exp Y=\exp X$.
    Moreover, $C_0\cap V^t\cong V^{t-1}$ is a non-trivial direct product of non-abelian simple groups since $t\geq 2$.
    In the direct product $B$ of non-abelian simple groups, the kernel $K_B$ of $\bar\psi\vert_B:B\to V^t$ is a direct factor with a complement isomorphic to $V^t$, so the inverse image $(Y_0\cap D)/R$ of $C_0\cap V^t$ in $B$ is isomorphic to $K_B\times V^{t-1}$, a non-trivial direct product of non-abelian simple groups.
    Since $Y_0$ is a proper subgroup of $Y$, this contradicts the choice of $Y$.
    Therefore $d(H)\leq 2$; since $\exp H=\exp Y=\exp X=\exp G$, we conclude that $G\in\mathcal T$.
\end{proof}

\begin{proof}[Proof of Corollary~\ref{cor:semisimple-normal-subgroup}]
    Since $N$ is a non-trivial direct product of non-abelian simple groups, $N$ is perfect with $R(N)=1$.
    Because $G/N$ is solvable, it follows that $G$ is non-solvable with solvable residual $D=G^{(\infty)}=N$.
    Then $D/R(D)=N$ and $[R(D),D]=1$, so Theorem~\ref{thm:radical-commutator} gives $G\in\mathcal T$.
\end{proof}

\noindent\textbf{Declaration on the use of generative AI.}
The authors used OpenAI’s ChatGPT to assist with literature searches, the development and checking of proofs, and the organisation and editing of the manuscript.
The authors take full responsibility for the originality, accuracy and integrity of the manuscript, including all results, proofs and references.

\bibliography{references}

\end{document}